\documentclass[oribibl]{svproc}
\usepackage[T1]{fontenc}
\usepackage[utf8]{inputenc}
\usepackage{lmodern}
\usepackage{url}
\usepackage{amsmath}
\usepackage{amssymb}
\usepackage{graphicx}
\usepackage{multirow}
\usepackage{microtype}
\usepackage{xspace}
\usepackage{xcolor}
\usepackage{tikz}
\usepackage{float}
\usetikzlibrary{positioning, arrows.meta}
\usepackage{textcomp}

\newcommand{\pc}{\mbox{\rm PC}}
\renewcommand{\b}[1]{\textbf{#1}}
\newcommand{\bY}{\b{Y}}

\newcommand{\cip}{\mbox{$\perp\!\!\!\perp$}}
\newcommand{\ind}[3]{\mbox{$#1 \, \cip\, #2 \mid #3$}}

\makeatletter
\@ifundefined{theorem}{}{}
\@ifundefined{lemma}{}{}
\@ifundefined{proposition}{}{}
\@ifundefined{corollary}{}{}
\@ifundefined{definition}{}{}
\@ifundefined{remark}{}{}
\@ifundefined{example}{}{}
\@ifundefined{qed}{\newcommand{\qed}{\hfill$\square$}}{}
\@ifundefined{proof}{\newenvironment{proof}{\par\noindent\textit{Proof.}\ }{\par\medskip}}{}
\makeatother

\newenvironment{paperabstract}{%
  \vspace{0.5em}
  \begin{center}
  \begin{minipage}{0.88\textwidth}
  \setlength{\parindent}{0pt}
  \footnotesize
  \setlength{\parskip}{0.45em}
  \noindent\textbf{Abstract.}\ }{%
  \end{minipage}
  \end{center}
  \vspace{0.5em}
}

\newcommand{\paperkeywords}[1]{%
  \par\smallskip
  \noindent\textit{Keywords:} #1
}

\titlerunning{Bounding the Probability of Causation}
\authorrunning{Demuru et al.}

\begin{document}
\mainmatter

\title{Bounding the Probability of Causation for General Outcomes,
with Covariates and Mediators}

\author{Giuseppe Demuru\inst{1} \and Monica Musio\inst{1}
\and A. Philip Dawid\inst{2}}

\tocauthor{Giuseppe Demuru, Monica Musio, Alexander Philip Dawid}

\institute{
Department of Mathematics and Computer Science, University of Cagliari, Italy\\
\and
Statistical Laboratory, University of Cambridge, UK\\
\email{\{giuseppe.demuru2,mmusio\}@unica.it}, \email{apd@statslab.cam.ac.uk}}

\maketitle

\thispagestyle{plain}
\pagestyle{plain}

\begin{paperabstract}

The Probability of Causation (PC) addresses whether an exposure was a
cause of an observed outcome in an individual case. Its evaluation
depends on potential outcomes that cannot be jointly observed, so PC
is generally only partially identified and the natural objective is
to derive informative bounds under suitable causal assumptions.

We study PC for a binary treatment and a discrete or continuous outcome.
Attribution is specified through two disjoint measurable outcome sets,
representing the treated-outcome event and the counterfactual alternatives
under no treatment. The formulation includes the binary case, exact
observed values of discrete outcomes, and grouped, ordinal or interval
contrasts.

We obtain sharp basic bounds and examine their refinement using
pre-treatment covariates in randomized and observational settings.
Our main results concern a binary mediator, under treatment exchangeability
and independence between the mediator and outcome response mechanisms.
Under complete mediation, we derive sharp bounds and show that the lower
bound coincides with the basic one for exhaustive contrasts.
For non-exhaustive contrasts, we characterize when residual outcome mass
permits strict improvement. Under partial mediation, we establish sharp
bounds and show that both endpoints can improve strictly even for a
binary outcome. The results clarify how causal structure and the
counterfactual contrast jointly determine the information available
for individual causal attribution.

\paperkeywords{Probability of Causation, Causes of Effects,
general outcomes, covariates, complete mediation, partial mediation}

\end{paperabstract}

\section{Introduction}
\label{sec:introduction}

Causal analysis is usually concerned with how an intervention would
affect an outcome in a population. This is the \emph{effects of causes}
perspective: one asks how the distribution of an outcome would change
under different treatment regimes. In many applications, however, the
relevant question is retrospective and individual-specific. Given that
an individual was exposed to a treatment and experienced a particular
outcome, the aim is to assess whether the exposure was a cause of that outcome.
This is the \emph{causes of effects} perspective, which is central in
legal, social and clinical contexts
\cite{DawidMusio2022,Pearl2015}.

The Probability of Causation (PC) formalizes this attribution question.
In the familiar binary setting, it measures the probability that an
outcome observed under exposure would not have occurred without that
exposure. In the structural causal literature, the coresponding
quantity is known as the Probability of Necessity
\cite{Pearl1999,TianPearl2000}. Its evaluation requires information
about the joint distribution of two potential outcomes that cannot
be observed together for the same individual. Consequently, even when
their marginal distributions are known, PC is generally not
point identified, and the analysis therefore focuses on deriving informative lower and upper bounds.

Most classical results concern binary treatments and binary outcomes
\cite{DawidMusioMurtas2017,Pearl1999,TianPearl2000}. In this setting,
basic bounds follow from the identified potential outcome marginals
through the Fr\'echet inequalities. Additional information may
restrict the joint distributions compatible with those marginals and
thereby sharpen the bounds. This occurs, for example, when information
is available on a pre-treatment covariate or on an intermediate
variable in the causal pathway. Covariate-based refinements have been
studied by Kuroki and Cai \cite{KurokiCai2011} and by Dawid, Musio
and Murtas \cite{DawidMusioMurtas2017}, while mediation information,
for a single binary mediator and for chains of mediators, has been
investigated in
\cite{DawidHumphreysMusio2024,DawidMurtasMusio2016}.

More recent work has extended the analysis beyond binary outcomes
and treatments. Li and Pearl \cite{LiPearl2024PNCTreatmentEffect}
consider non-binary treatments and effects; Zhang et al.\
\cite{Zhang2025Identifying} study probabilities of necessity for an
exact ordinal outcome relative to a specified counterfactual event;
Sun, Shi and Zhao \cite{SunShiZhao2025} derive bounds for ordinal
threshold contrasts under complete mediation; and Wang et al.\
\cite{Wang2026Multivalued} consider partial mediation with
multivalued treatment, mediator and outcome variables. These
developments make it increasingly important to specify both the
counterfactual question being addressed and the causal assumptions
under which the resulting bounds are obtained.

In this paper, we study PC for a binary treatment \(X\) and an
outcome \(Y\), discrete or continuous, taking values in a general
measurable outcome space \(\mathcal Y\).
The attribution question is specified through two non-empty,
disjoint measurable sets of outcome values,
\(\Omega_0,\Omega_1\subseteq\mathcal Y\). Writing \(Y(x)\) for
the potential outcome under treatment level \(x\), we define
\[
    \pc(\Omega_0,\Omega_1)
    :=
    \Pr\bigl(
        Y(0)\in\Omega_0
        \mid X=1,\;Y(1)\in\Omega_1
    \bigr),
\]
whenever the conditioning event has positive probability.
The set \(\Omega_1\) specifies the treated-outcome event to which
attribution refers, while \(\Omega_0\) specifies the outcomes under
no treatment regarded as the relevant counterfactual alternatives.

This formulation includes several familiar attribution questions.
For a binary outcome, taking \(\Omega_0=\{0\}\) and
\(\Omega_1=\{1\}\) gives the usual binary PC. When the evidence is
an exact treated value \(y\) of a discrete outcome, setting
\(\Omega_1=\{y\}\) allows the counterfactual alternatives to range
from a single different value to the whole complement
\(\mathcal Y\setminus\{y\}\). More generally, either set may
contain several outcome values, such as categories defined by an
ordinal threshold or, for a continuous outcome, intervals.
Different choices of \(\Omega_0\) and \(\Omega_1\) therefore define
different counterfactual attribution questions.

A central distinction is whether the counterfactual contrast is
\emph{exhaustive}, meaning
\(\Omega_0\cup\Omega_1=\mathcal Y\), or leaves some outcome
values outside the two sets. In the latter case, we define the
residual outcome set
\(\Omega_R=\mathcal Y\setminus(\Omega_0\cup\Omega_1)\).
Its values remain possible outcomes but are not included in the
chosen contrast. As our results show, the presence of residual outcome values can
substantially affect what the causal structure reveals about PC and
may lead to narrower bounds.

We first obtain the sharp basic bounds for a general counterfactual
contrast and examine their refinement using a pre-treatment covariate, distinguishing randomized and observational
settings.

The main results concern a binary mediator \(M\), under treatment
exchangeability and independence between the mediator and outcome
response mechanisms. Under complete mediation, treatment affects the
outcome entirely through \(M\).
We derive sharp bounds for arbitrary counterfactual contrasts and
characterize their relation to the basic bounds. For exhaustive
contrasts, the complete mediation lower bound coincides with the
basic lower bound. For non-exhaustive contrasts, we characterize
precisely when residual outcome mass permits a strict improvement.

We then consider partial mediation, allowing treatment to affect the outcome both through the mediator and directly. In this setting, we establish sharp bounds and show that they are
always at least as informative as the basic bounds. In particular, both
endpoints can improve strictly even for a binary outcome. Thus, unlike
under complete mediation, a strict improvement in the lower bound does
not require residual outcome mass. Finally, complete mediation is
obtained as the special case in which treatment has no direct effect
on the outcome when the mediator is held fixed.

The remainder of the paper is organized as follows.
Section~\ref{sec:pc_setup} develops the counterfactual formulation
and introduces the core assumptions.
Section~\ref{sec:basic_bounds} presents the basic bounds, and
Section~\ref{sec:covariate} considers covariate information.
Sections~\ref{sec:complete_mediation} and
\ref{sec:partial_mediation} develop the complete and partial
mediation analyses, respectively. The final section discusses the
implications of the results, their relation to existing work and
possible extensions.
\section{The Probability of Causation for General Outcomes}
\label{sec:pc_setup}

\subsection{The individual causal question and its counterfactual formulation}
\label{subsec:individual_case}

Consider an individual, denoted by \(A\), who experienced a particular outcome
after a specific exposure. As a simple motivating example, imagine a woman
named Ann who had a headache, took an aspirin, and whose headache subsequently
disappeared. The retrospective causal question is whether Ann's relief was
caused by taking the aspirin. The outcome has already occurred; what we would
like to know is whether the observed exposure was responsible for it.

We describe this question using potential outcomes, following the framework
originating with Neyman and developed in the modern causal inference literature
by Rubin and others \cite{Holland1986,Neyman1923,Rubin1974}. Let \(X\) denote
a binary treatment, with \(X=1\) indicating exposure and \(X=0\) no exposure.
For \(x\in\{0,1\}\), let \(Y(x)\) denote the outcome that would be observed
under an intervention setting treatment to \(x\). We may denote such an
intervention by \(X\leftarrow x\), or equivalently by \(do(X=x)\) in Pearl's
notation \cite{Pearl2009Causality}.

Individual causal attribution is naturally framed in terms of a \emph{but-for} question: would the outcome observed after treatment have been different had
the individual not been treated? 
In the binary outcome setting, this question takes a particulary simple form: for a treated individual with \(Y(1)=1\), one asks whether the corresponding untreated potential outcome would have been \(Y(0)=0\).
This is the standard binary formulation in the foundational literature \cite{DawidMusioMurtas2017,Pearl1999,TianPearl2000}.

When the outcome can take more than two values, however, saying that it would
have been ``different'' without treatment is no longer sufficient to specify
the causal question. Suppose, for example, that an outcome has three levels
representing no response, partial response and complete response, and that a
treated individual experiences a complete response. We might ask whether,
without treatment, that individual would have experienced any outcome other
than complete response. Alternatively, we might ask the more specific question
of whether the individual would have experienced no response at all. Both are
legitimate causal questions, but they refer to different counterfactual
alternatives.

We therefore consider an outcome \(Y\) taking values in a general measurable
outcome space \(\mathcal{Y}\). The outcome may be categorical or ordinal,
with a finite set of values that we may write as
\[
    \mathcal{Y}=\{0,1,\ldots,J-1\},
    \qquad J\geq2,
\]
or it may be continuous. For a categorical outcome, the numerical labels
do not necessarily imply an ordering; when the outcome is ordinal, this
will be stated explicitly. All sets of outcome values considered below
are assumed to be measurable.

Suppose first that the outcome is discrete, and that the exact outcome observed
under treatment is \(y\in\mathcal{Y}\). The treated response is then represented
by the event \(Y(1)=y\). To specify what would count as a relevant counterfactual
alternative under no treatment, let
\[
    \Omega_0\subseteq\mathcal{Y}\setminus\{y\}
\]
be a non-empty set. The event \(Y(0)\in\Omega_0\) represents the untreated
outcomes that are relevant to the particular attribution question being asked.

For example, if the outcome is ordered and larger values represent a better
response, one may take
\[
    \Omega_0=\{r\in\mathcal{Y}:r<y\},
\]
and ask whether the individual would have experienced a lower response without
treatment. If instead
\[
    \Omega_0=\mathcal{Y}\setminus\{y\},
\]
the question is whether treatment was necessary for attaining exactly the
observed level \(y\), irrespective of which different outcome would otherwise
have occurred. More specific alternatives can be represented by smaller sets,
including a single level \(\Omega_0=\{y'\}\), with \(y'\neq y\).

The outcome information under treatment may also be expressed as an event
containing more than one value. This is useful, for example, when the outcome
of interest is defined by reaching a clinically or substantively meaningful
category rather than by attaining one exact value. Note that, for a continuous outcome, the event \(Y(1)=y\) has
probability zero, whereas our formulation requires a conditioning
event of positive probability, such as an interval containing the
observed value.

The attribution question is consequently specified by two non-empty measurable subsets
\(\Omega_0,\Omega_1\subseteq\mathcal{Y}\), required to be disjoint:
\[
    \Omega_0\cap\Omega_1=\varnothing.
\]
We refer to the pair \((\Omega_0,\Omega_1)\) as a
\emph{counterfactual contrast}. The set \(\Omega_1\) specifies the outcome
event under treatment to which the attribution question refers, while
\(\Omega_0\) specifies the alternative outcomes under no treatment that are
relevant to that question. 

For an individual \(A\) who received treatment and whose treated outcome
belongs to \(\Omega_1\), the Probability of Causation relative to the chosen
contrast is
\begin{equation}
    \pc_A(\Omega_0,\Omega_1)
    :=
    \Pr\bigl(
        Y_A(0)\in\Omega_0
        \mid
        X_A=1,\,
        Y_A(1)\in\Omega_1
    \bigr).
    \label{eq:PC_def_individual}
\end{equation}

Thus, once the treated-outcome information and the relevant counterfactual
alternatives have been specified, \(\pc_A(\Omega_0,\Omega_1)\) quantifies the
probability that the untreated outcome of the individual would have
belonged to \(\Omega_0\).

\subsection{Exhaustive and non-exhaustive counterfactual contrasts}
\label{subsec:contrasts}

The two sets defining the counterfactual contrast need not cover the entire
outcome space. This gives rise to a distinction that will become important
later in the analysis.

We call the contrast \emph{exhaustive} when
\[
    \Omega_0\cup\Omega_1=\mathcal{Y},
\]
and \emph{non-exhaustive} otherwise.

For an exhaustive contrast, every possible outcome belongs either to the
treated-outcome event \(\Omega_1\) or to the specified counterfactual
alternative \(\Omega_0\). Consequently, conditional on the treated outcome
belonging to \(\Omega_1\), the event \(Y(0)\in\Omega_0\) is equivalent to
saying that without treatment the outcome would have fallen outside
\(\Omega_1\).

For a non-exhaustive contrast, some outcome values belong to neither
\(\Omega_0\) nor \(\Omega_1\). We collect them in the
\emph{residual outcome set}
\[
    \Omega_R
    :=
    \mathcal{Y}\setminus(\Omega_0\cup\Omega_1).
\]
Thus, an exhaustive contrast has \(\Omega_R=\varnothing\), whereas a
non-exhaustive contrast has \(\Omega_R\neq\varnothing\).

The values in \(\Omega_R\) remain possible outcomes, but they are not included
among the counterfactual alternatives represented by \(\Omega_0\). A
non-exhaustive contrast therefore asks a more specific question than whether
the untreated outcome would simply have fallen outside the treated-outcome
event. It asks whether the untreated outcome would have belonged to the
particular set \(\Omega_0\).

In the binary formulation with
\[
    \mathcal{Y}=\{0,1\},\qquad
    \Omega_0=\{0\},\qquad
    \Omega_1=\{1\},
\]
the contrast is necessarily exhaustive. Ordinal threshold contrasts in which
the two sets correspond to opposite sides of the same threshold are exhaustive
as well \cite{SunShiZhao2025}. With outcomes taking more than two values,
however, non-exhaustive contrasts arise naturally whenever only some of the
possible counterfactual alternatives are relevant to the attribution question
\cite{Zhang2025Identifying}.

As will be seen later, it is not only the existence of residual outcome values
but also the probability mass assigned to them that can affect how much
additional information about PC is provided by the causal structure.

\paragraph{Example: PC on a Likert scale.}

Consider a study evaluating the effect of an intervention on an individual's
attitude towards a policy.\\
Suppose that attitude is recorded on a five-point scale
\(\mathcal{Y}=\{0,1,2,3,4\}\), where \(0\): Strongly Disagree,
\(1\): Disagree, \(2\): Neutral, \(3\): Agree, and  \(4\): Strongly Agree.
Suppose that an individual receives the intervetion and is observed with
\(Y=2\), so that \(\Omega_1=\{2\}\).

If \(\Omega_0=\{0,1,3,4\}\), the contrast is exhaustive and PC asks whether,
without the intervention, the individual would have had any response other
than Neutral. If instead \(\Omega_0=\{0,1\}\), the question is more specific:
would the individual's attitude have been negative without the intervention?
In this case the contrast is non-exhaustive and the residual outcome set is
\(\Omega_R=\{3,4\}\).

The same framework can also accommodate a broader treated-outcome event. For
example, taking \(\Omega_1=\{3,4\}\) and \(\Omega_0=\{0,1\}\), PC concerns
the probability that an individual with a positive attitude under treatment
would have had a negative attitude without treatment, while the Neutral level
belongs to the residual set.

\paragraph{Example: a continuous outcome.}
Suppose instead that the outcome is a continuously distributed pain
score on a scale from \(0\) to \(100\), and that a treated individual
reports a score of \(20\). Since a single value has probability zero,
we take as the treated-outcome event an interval of positive probability
containing the observed score, for instance \(\Omega_1=[15,25]\).
The choice of \(\Omega_0=(50,100]\) asks whether, without treatment,
the individual's pain would have been severe; the scores in
\([0,15)\cup(25,50]\) then form the residual set. The behavior of
the bounds as \(\Omega_1\) is made narrower around the observed
value is examined in Section~\ref{sec:basic_bounds}.

\subsection{From the individual case to a reference population}
\label{subsec:reference_population}

The quantity \(\pc_A(\Omega_0,\Omega_1)\), as formulated in
\eqref{eq:PC_def_individual}, concerns one specific individual and depends on both of
that individual's potential outcomes, \(Y_A(0)\) and \(Y_A(1)\). These two
quantities can never be observed together. If \(A\) receives treatment,
information about the treated response is available, whereas the response that
would have occurred without treatment remains counterfactual. This is the
fundamental problem of causal inference \cite{Holland1986}.

Population data are therefore needed to provide information about the
unobserved counterfactual response. To use such information for the individual
case, a reference population must be chosen whose members are regarded as
sufficiently comparable to the individual under consideration
\cite{DawidMusio2022GroupLevel}.

We assume that, given the information available for the attribution
question, individual \(A\) can be regarded as exchangeable with
 these individuals, so that their
potential outcome distribution can represent the uncertainty
about \(A\)'s unobserved response.
The individual label \(A\) is therefore suppressed, and \(Y(0)\) and \(Y(1)\)
denote the potential outcomes of a generic individual from the chosen reference
population. The corresponding population quantity is
\begin{equation}
    \pc(\Omega_0,\Omega_1)
    :=
    \Pr\bigl(
        Y(0)\in\Omega_0
        \mid
        X=1,\,
        Y(1)\in\Omega_1
    \bigr).
    \label{eq:PC_def_population}
\end{equation}

Expression~\eqref{eq:PC_def_population} is still formulated in counterfactual terms and cannot be directly evaluated from observed data. Additional assumptions are therefore
required to derive information
about this probability.

\subsection{Core assumptions}
\label{subsec:assumptions}

To obtain empirical bounds for
\(\pc(\Omega_0,\Omega_1)\), we first need assumptions that allow the marginal
distributions of the potential outcomes to be related to observed data. We therefore proceed under the following conditions.

\paragraph{Consistency.}

For an individual who actually receives treatment level \(x\), the observed
outcome agrees with the corresponding potential outcome:
\[
    X=x
    \quad\Longrightarrow\quad
    Y=Y(x),
    \qquad x\in\{0,1\}.
\]
Consistency links the potential outcome defined under an
intervention with the observed outcome when that treatment level is actually
received.

\paragraph{Treatment exchangeability.}

Let
\[
    \bY=\bigl(Y(0),Y(1)\bigr)
\]
denote the pair of potential outcomes. We assume
\[
    X\,\cip\,\bY.
\]
This condition states that treatment assignment is independent of the
potential responses that individuals would have under either treatment level.
In a randomized experiment this indipendence follows from the treatment
assignment mechanism; outside that setting it represents a substantive causal
assumption \cite{RosenbaumRubin1983}. Note that \emph{exchangeability} here concerns treatment assignment
within the reference population, rather than the assumption that
individual \(A\) is exchangeable with its members, introduced in
Section~\ref{subsec:reference_population}. 

Together with consistency, treatment exchangeability allows the marginal
distributions of the potential outcomes to be identified from observed data.
For every measurable set \(B\subseteq\mathcal{Y}\),
\[
    \Pr\bigl(Y(x)\in B\bigr)
    =
    \Pr(Y\in B\mid X=x),
    \qquad x\in\{0,1\}.
\]
The marginal probabilities required for the analysis can then be obtained from the observed treatment-specific outcome distributions.

\paragraph{Positivity.}

Both treatment levels must occur with positive probability:
\[
    \Pr(X=x)>0,
    \qquad x=0,1.
\]
In addition, for the Probability of Causation to be well defined, the treated-outcome event on which it is conditioned must itself have positive probability:
\[
    \Pr(Y\in\Omega_1\mid X=1)>0.
\]
Further positivity conditions will be specified when additional variables enter the analysis.

\paragraph{No interference.}

Finally, we assume that the potential outcome of one individual does not
depend on the treatments assigned to other individuals. To make this statement
explicit, suppose that the population contains \(N\) individuals and write
\[
    Y_i(x_1,\ldots,x_N)
\]
for the potential outcome of individual \(i\) under the joint treatment
assignment \((x_1,\ldots,x_N)\), where \(x_j\) denotes the treatment assigned
to individual \(j\). No interference requires
\[
    Y_i(x_1,\ldots,x_N)=Y_i(x_i).
\]
Thus the potential outcome of individual \(i\) depends only on that individual's own treatment assignment and not on the treatments assigned to the other
members of the population.

Under these assumptions, the treatment assignment can be removed from the
conditioning in \eqref{eq:PC_def_population}. The Probability of Causation can
thus be written as
\begin{equation}
    \pc(\Omega_0,\Omega_1)
    =
    \frac{
        \Pr\bigl(
            Y(0)\in\Omega_0,\,
            Y(1)\in\Omega_1
        \bigr)
    }{
        \Pr\bigl(
            Y(1)\in\Omega_1
        \bigr)
    }.
    \label{eq:PC_ratio}
\end{equation}

The denominator is identified from observed data:
\[
    \Pr\bigl(Y(1)\in\Omega_1\bigr)
    =
    \Pr(Y\in\Omega_1\mid X=1)>0.
\]
The marginal probability of the counterfactual event under no treatment is
identified in the same way:
\[
    \Pr\bigl(Y(0)\in\Omega_0\bigr)
    =
    \Pr(Y\in\Omega_0\mid X=0).
\]

What remains unknown is the joint counterfactual probability in the numerator,
\[
    \Pr\bigl(
        Y(0)\in\Omega_0,\,
        Y(1)\in\Omega_1
    \bigr),
\]
because the two potential outcomes of the same individual are never jointly
observed. The next section considers how this joint probability, and hence the
Probability of Causation, can be bounded using the identified marginal
information alone. The resulting basic bounds provide a fundamental basis for subsequent analysis and further developments on the Probability of Causation.

\section{The basic bounds}
\label{sec:basic_bounds}

The core assumptions introduced in Section~\ref{subsec:assumptions} identify the marginal distributions of
\(Y(0)\) and \(Y(1)\), but they do not identify their joint distribution.

Write
\[
\begin{aligned}
    p_0
    &:=\Pr(Y(0)\in\Omega_0)
      =\Pr(Y\in\Omega_0\mid X=0),\\
    p_1
    &:=\Pr(Y(1)\in\Omega_1)
      =\Pr(Y\in\Omega_1\mid X=1),
\end{aligned}
\]
with \(p_1>0\).

Basic bounds on \(\pc(\Omega_0,\Omega_1)\) can be obtained from these
marginals by means of the Fr\'echet inequalities. For any
two events \(A\) and \(B\),
\[
    \max\{0,\Pr(A)+\Pr(B)-1\}
    \leq
    \Pr(A\cap B)
    \leq
    \min\{\Pr(A),\Pr(B)\}.
\]
The lower limit represents the overlap that must occur when the two marginal
probabilities sum to more than one, whereas the upper limit is determined by
the smaller of the two marginals.
Applying the Fréchet inequalities to the numerator of \(\pc(\Omega_0,\Omega_1)\), with
\(A=\{Y(0)\in\Omega_0\}\) and \(B=\{Y(1)\in\Omega_1\}\), and using the identification results above, gives

\begin{equation}
    \frac{
        \max\bigl\{
            0, p_0+p_1 -1
        \bigr\}
    }{
        p_1
    }
    \leq
    \pc(\Omega_0,\Omega_1)
  \leq
    \min\left\{
        1,\,
        \frac{
            p_0
        }{
           p_1
        }
    \right\}.
\label{eq:basic_bounds}
\end{equation}

We denote the lower and upper endpoints in \eqref{eq:basic_bounds} by
\(L_{\mathrm{basic}}\) and \(U_{\mathrm{basic}}\), respectively.

The Fréchet bounds are sharp. For fixed marginal distributions of
\(Y(0)\) and \(Y(1)\), there exist joint distributions of the two potential
outcomes that attain each endpoint of \eqref{eq:basic_bounds}.

To see this, let
\[
    q:=\Pr(Y(0)\in\Omega_0,Y(1)\in\Omega_1).
\]
For any \(q\) satisfying the Fr\'echet inequalities
\[
    \max\{0,p_0+p_1-1\}\leq q\leq\min\{p_0,p_1\},
\]
the following table defines a joint distribution with the required margins:
\[
\begin{array}{c|cc}
 & Y(1)\in\Omega_1 & Y(1)\notin\Omega_1\\
\hline
Y(0)\in\Omega_0
 & q & p_0-q\\
Y(0)\notin\Omega_0
 & p_1-q & 1-p_0-p_1+q
\end{array}
\]
All entries in the table are nonnegative. Once a cell has been selected, the two potential outcomes
can be drawn independently from their respective marginal distributions,
conditional on belonging to the sets specified by that cell.
This preserves the full marginal distributions of \(Y(0)\) and \(Y(1)\),
including any probability mass assigned to the residual set \(\Omega_R\).
Since \(\pc(\Omega_0,\Omega_1)=q/p_1\), varying \(q\) over the stated
interval attains every value between the two bounds in
\eqref{eq:basic_bounds}, establishing sharpness. Hence, without any
additional information, the interval
\([L_{\mathrm{basic}},U_{\mathrm{basic}}]\)
cannot be further narrowed.

This derivation does not require any assumption about the pathway
through which treatment affects the outcome. The basic bounds rely
only on the identified marginal distributions. As will be shown in
the following sections, further causal information may restrict
their joint behavior and lead to narrower bounds.

\paragraph{The balance of probabilities.}
For an exhaustive contrast,
\(\Omega_0=\mathcal Y\setminus\Omega_1\), so PC is the probability
that the treated-outcome event would not have occurred without
treatment. In this case,
\[
    1-p_0=\Pr(Y\in\Omega_1\mid X=0).
\]
When \(1-p_0>0\), we define the causal Risk Ratio for the event
\(\Omega_1\) by
\[
    \mathrm{RR}_{\Omega_1}
    :=
    \frac{\Pr(Y\in\Omega_1\mid X=1)}
         {\Pr(Y\in\Omega_1\mid X=0)}
    =
    \frac{p_1}{1-p_0}.
\]
The bounds in \eqref{eq:basic_bounds} can then be written as
\begin{equation}
    \max\left\{
        0,\,
        1-\frac{1}{\mathrm{RR}_{\Omega_1}}
    \right\}
    \leq
    \pc(\Omega_0,\Omega_1)
    \leq
    \min\left\{1,\frac{p_0}{p_1}\right\}.
    \label{eq:basic_binary_bounds}
\end{equation}

For a binary outcome with \(\Omega_0=\{0\}\) and
\(\Omega_1=\{1\}\), these reduce to the standard PC bounds in the binary setting
\cite{DawidMusioMurtas2017,Pearl1999,TianPearl2000}.
Their relevance becomes particularly clear in legal applications, such as
in civil litigation, where causation is typically assessed according to the
\emph{balance of probabilities} standard: the causal claim must be judged
``more probable than not'', that is, \(\pc(\Omega_0,\Omega_1)>0.5\).

Here, \(\mathrm{RR}_{\Omega_1}>2\) guarantees
\(L_{\mathrm{basic}}>0.5\), and hence satisfies this standard under
the assumptions used to derive the bounds. The converse does not hold:
\(\mathrm{RR}_{\Omega_1}\leq2\) does not imply
\(\pc(\Omega_0,\Omega_1)\leq0.5\) 
\cite{Dawid2011,DawidMusioMurtas2017,Greenland1999}.

For a non-exhaustive contrast, \(1-p_0\) also includes the residual
probability mass under no treatment, so the Risk Ratio alone no longer
determines the lower bound. The criterion is then assessed directly from
\eqref{eq:basic_bounds}, which gives \[ L_{\mathrm{basic}}>0.5\quad\Longleftrightarrow\quad
    p_1>2(1-p_0).
\]

\paragraph{Outcome sets of small probability.}
It is of interest to examine how the basic bounds behave when the probabilities associated with the chosen outcome sets are small or zero, and under what conditions they reduce to the uninformative interval \([0,1]\). Expressing the basic bounds explicitly as
\[
    L_{\mathrm{basic}}
    =\max\left\{0,1-\frac{1-p_0}{p_1}\right\},
    \qquad
    U_{\mathrm{basic}}
    =\min\left\{1,\frac{p_0}{p_1}\right\},
\]
note that, for \(p_1>0\), the extreme cases \(p_0=0\) and \(p_0=1\) give PC equal to \(0\) and \(1\), respectively. More generally, \[
    L_{\mathrm{basic}}=0
    \quad\Longleftrightarrow\quad
    p_1\leq 1-p_0,
    \qquad
    U_{\mathrm{basic}}=1
    \quad\Longleftrightarrow\quad
    p_1\leq p_0.
\]
Consequently, they degenerate to the trivial interval \([0,1]\) if and only if
\[
    p_1\leq\min\{p_0,1-p_0\}.
\]
For a fixed \(p_0\) with \(0<p_0<1\), this condition is satisfied for sufficently small positive values of \(p_1\), as may occur when \(\Omega_1\) is narrowed around an observed value of a continuous outcome.
When both \(p_0\) and \(p_1\) are sufficiently small, the lower bound is zero, while the upper bound depends on their ratio \(p_0/p_1\). In particular, if this ratio tends to zero, the upper bound also tends to zero.
On the other hand, when \(p_1\) is small and \(p_0\) is close to one, the upper bound equals one, but the lower bound remains positive if \(p_1>1-p_0\). 
Thus, small outcome-set probabilities do not necessarily lead to trivial bounds: what matters is the magnitude of \(p_1\) relative to \(p_0\) and \(1-p_0\).

\section{Covariate information}
\label{sec:covariate}

We now consider how additonal information on a pre-treatment covariate
\(S\) can be used to refine the bounds on the Probability of Causation.
For simplicity, we suppose that \(S\) takes values in a finite set
\(\mathcal{S}\) with $\Pr(S=s)>0, \ s\in\mathcal{S} $. 
The role of such information depends importantly on the
way treatment is assigned.

\begin{figure}[ht]
\centering

\begin{minipage}{0.42\textwidth}
\centering
\begin{tikzpicture}[
    node distance=2.2cm,
    var/.style={circle, draw, minimum size=8mm},
    arrow/.style={-{Latex[length=2mm]}, thick}
]
\node[var] (S) {\(S\)};
\node[var, below left=1.2cm and 1.2cm of S] (X) {\(X\)};
\node[var, below right=1.2cm and 1.2cm of S] (Y) {\(Y\)};

\draw[arrow] (S) -- (Y);
\draw[arrow] (X) -- (Y);
\end{tikzpicture}

\small (a) Randomized setting
\end{minipage}
\hfill
\begin{minipage}{0.42\textwidth}
\centering
\begin{tikzpicture}[
    node distance=2.2cm,
    var/.style={circle, draw, minimum size=8mm},
    arrow/.style={-{Latex[length=2mm]}, thick}
]
\node[var] (S) {\(S\)};
\node[var, below left=1.2cm and 1.2cm of S] (X) {\(X\)};
\node[var, below right=1.2cm and 1.2cm of S] (Y) {\(Y\)};

\draw[arrow] (S) -- (X);
\draw[arrow] (S) -- (Y);
\draw[arrow] (X) -- (Y);
\end{tikzpicture}

\small (b) Observational setting
\end{minipage}

\caption{Role of a pre-treatment covariate \(S\). In the randomized setting,
treatment assignment is independent of \(S\), which may nevertheless carry
prognostic information about the outcome. In the observational setting,
\(S\) may also be associated with treatment assignment and is assumed
sufficient to achieve treatment exchangeability conditional on \(S\).}
\label{fig:covariate_settings}
\end{figure}
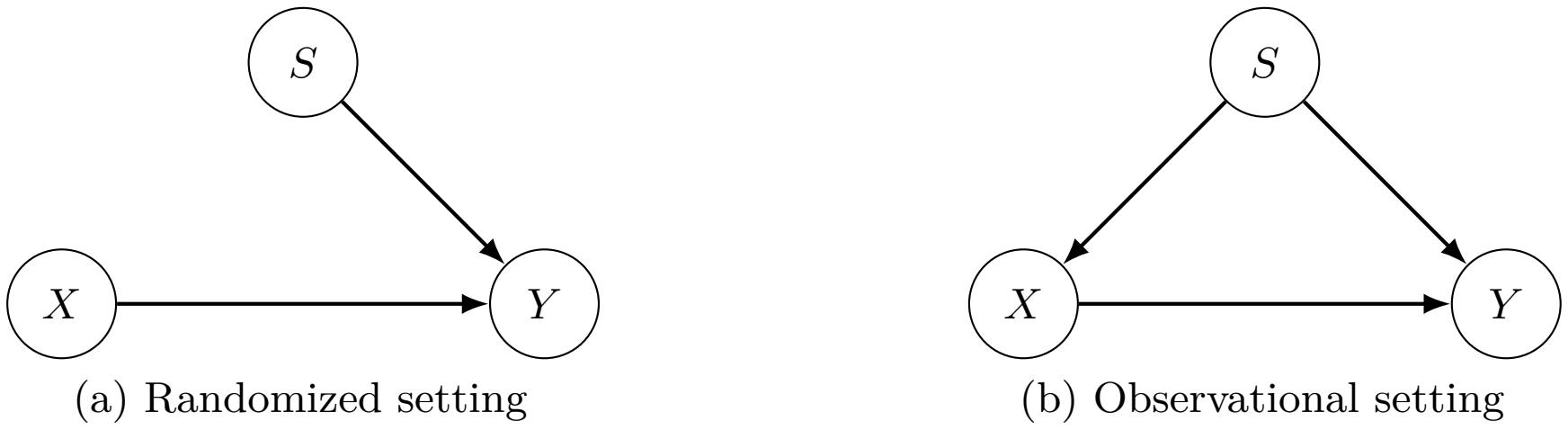

Consider first a randomized study. In this case treatment assignment is
independent of both the covariate and the potential outcomes,
\[
    X\,\cip\,(S,\bY),
    \qquad
    \bY=(Y(0),Y(1)).
\]
The covariate is not needed to identify the marginal distributions of the
potential outcomes, since the unconditional exchangeability assumption of
Section~\ref{subsec:assumptions} already holds. Nevertheless, \(S\) may be
prognostic: individuals with different values of \(S\) may have different
response distributions. 

Taking this information into account can then provide
more informative bounds on PC
\cite{DawidMusio2022,DawidMusioMurtas2017,KurokiCai2011}.

The situation is different in an observational study, where \(S\) may also
be associated with treatment assignment. Unconditional exchangeability need
no longer hold, and we instead assume
\[
    \ind{X}{\bY}{S}.
\]
Thus, within each value of \(S\), treatment assignment is independent of the
pair of potential outcomes. In this sense \(S\) is a sufficient covariate
\cite{DawidMusioMurtas2017,GuoDawid2010,RosenbaumRubin1983}. We also require conditional positivity,
\[
    \Pr(X=x\mid S=s)>0,
    \qquad
    x\in\{0,1\},\quad s\in\mathcal{S}.
\]
The randomized setting can be regarded as a special case of this framework.
The important distinction is that, under randomization, \(S\) provides
additional information about the response but is not required for
identification. In the observational setting, by contrast, conditioning on
\(S\) may be necessary to identify the relevant counterfactual probabilities.

\subsection{Stratum-specific analysis for an observed individual covariate}
\label{subsec:covariate_stratum_observed}

For a fixed counterfactual contrast \((\Omega_0,\Omega_1)\), define
\[
    p_0(s):=\Pr(Y(0)\in\Omega_0\mid S=s),
    \qquad
    p_1(s):=\Pr(Y(1)\in\Omega_1\mid S=s).
\]
Under conditional exchangeability and consistency, these probabilities are
identified from the observed data as
\[
    p_0(s)=\Pr(Y\in\Omega_0\mid X=0,S=s),
    \qquad
    p_1(s)=\Pr(Y\in\Omega_1\mid X=1,S=s).
\]

Suppose first that \(S\) is also observed for the individual whose causation
probability is being assessed, with \(S=s\). Provided \(p_1(s)>0\), the
relevant quantity is
\[
    \pc(s)
    :=
    \Pr\bigl(
        Y(0)\in\Omega_0
        \mid
        X=1,\,
        Y(1)\in\Omega_1,\,
        S=s
    \bigr).
\]
Conditional exchangeability allows the conditioning on treatment to be
removed within the stratum. The basic analysis can then be applied using
\(p_0(s)\) and \(p_1(s)\), giving
\begin{equation}
    \frac{
        \max\{0,p_0(s)+p_1(s)-1\}
    }{
        p_1(s)
    }
    \leq
    \pc(s)
    \leq
    \min\left\{
        1,\,
        \frac{p_0(s)}{p_1(s)}
    \right\}.
    \label{eq:covariate_stratum_bounds}
\end{equation}

Thus, when the value of \(S\) is known for the individual, the appropriate
reference population can be restricted to individuals having the same
covariate value
\cite{DawidMusio2022, DawidMusioMurtas2017, KurokiCai2011}.

\subsection{Covariate-adjusted bounds}
\label{subsec:covariate_unobserved}

The more interesting case arises when \(S\) is observed in the study population but not for the individual under consideration. The target remains \(\pc(\Omega_0,\Omega_1)\), and the problem is to determine how this additional covariate information can be used to refine its bounds.

Under conditional exchangeability, the conditioning on \(X=1\) cannot in
general be removed from this target. In particular, the relevant probability
of the counterfactual control outcome is
\begin{equation}
    p_0^{[1]}
    :=
    \Pr(Y(0)\in\Omega_0\mid X=1).
    \label{eq:p01_definition}
\end{equation}
Here the subscript \(0\) refers to the potential outcome under no treatment,
whereas the superscript \([1]\) indicates that the probability refers to the
subpopulation that actually received treatment.

Conditioning on \(S\), and using conditional exchangeability, gives
\begin{equation}
    p_0^{[1]}
    =
    \sum_{s\in\mathcal{S}}
    p_0(s)\Pr(S=s\mid X=1).
    \label{eq:p01_standardization}
\end{equation}
Thus the counterfactual control response for a treated individual is obtained
by averaging the stratum-specific control probabilities according to the
distribution of \(S\) among the treated. Under randomization, this distinction disappears, since
\[
    \Pr(S=s\mid X=1)
    =
    \Pr(S=s\mid X=0)
    =
    \Pr(S=s),
\]
and hence
\[
    p_0^{[1]}
    =
    \Pr(Y\in\Omega_0\mid X=0).
\]
In an observational study, however, the distribution of \(S\) may differ
between the treated and control groups, so this equality does not generally
hold. The counterfactual control probability relevant to PC must then be
standardized to the covariate distribution among the treated, as in
\eqref{eq:p01_standardization}.

To obtain the covariate-adjusted bounds, we consider directly the joint
counterfactual probability in the numerator of PC. Conditioning on \(S\)
within the treated population and using conditional exchangeability gives
\[
\begin{aligned}
&\Pr\bigl(
    Y(0)\in\Omega_0,\,
    Y(1)\in\Omega_1
    \mid X=1
\bigr)
\\
&\qquad =
\sum_{s\in\mathcal{S}}
\Pr\bigl(
    Y(0)\in\Omega_0,\,
    Y(1)\in\Omega_1
    \mid S=s
\bigr)
\Pr(S=s\mid X=1).
\end{aligned}
\]
Applying the Fr\'echet inequalities within each stratum, and using the
identified denominator
\(\Pr(Y\in\Omega_1\mid X=1)>0\), gives
\begin{equation}
\begin{aligned}
    L_S
    &:=
    \frac{
        \displaystyle
        \sum_{s\in\mathcal{S}}
        \max\{0,p_0(s)+p_1(s)-1\}
        \Pr(S=s\mid X=1)
    }{
        \Pr(Y\in\Omega_1\mid X=1)
    }
    \\
    &\leq
    \pc(\Omega_0,\Omega_1)
    \\
    &\leq
    \frac{
        \displaystyle
        \sum_{s\in\mathcal{S}}
        \min\{p_0(s),p_1(s)\}
        \Pr(S=s\mid X=1)
    }{
        \Pr(Y\in\Omega_1\mid X=1)
    }
    =:
    U_S .
\end{aligned}
\label{eq:covariate_bounds}
\end{equation}

A small point requires attention when \(p_1(s)=0\). In such a stratum the
stratum-specific PC is not defined, since the event on which it is conditioned
has probability zero. This creates no difficulty for the aggregate bounds:
both
\[
    \max\{0,p_0(s)+p_1(s)-1\}
    \quad\text{and}\quad
    \min\{p_0(s),p_1(s)\}
\]
are equal to zero, so the stratum simply makes no contribution to either
bound.

The bounds in \eqref{eq:covariate_bounds} are sharp under the assumptions
above. Since no further restrictions link the joint distributions of the
potential outcomes across covariate strata, the relevant Fr\'echet extremes
can be attained simultaneously in all strata.

Equation~\eqref{eq:covariate_bounds} also shows that
\([L_S,U_S]=[0,1]\) if and only if
\[
    p_1(s)\leq\min\{p_0(s),1-p_0(s)\}
\]
for every stratum with \(\Pr(S=s\mid X=1)>0\).
Thus a small aggregate probability of the treated-outcome
event does not by itself make the covariate-adjusted bounds
trivial: the probabilities in all strata represented among
the treated must also be considered.

\subsection{Comparison with the basic bounds}
\label{subsec:covariate_comparison}

It is useful to compare the covariate-adjusted bounds with those obtained
without using the stratum-specific information
\cite{DawidMusio2022, DawidMusioMurtas2017,KurokiCai2011}.

Consider first the randomized setting. Since treatment assignment is
independent of \(S\), the distribution of the covariate is the same in the
treated and control groups, and
\[
    p_0^{[1]}
    =
    \Pr(Y\in\Omega_0\mid X=0).
\]
Thus, if the information on \(S\) is ignored, the bounds reduce to the basic
bounds of Section~\ref{sec:basic_bounds}. In this case ignoring \(S\) does not
affect identification, but may result in a wider interval
\cite{DawidMusioMurtas2017,KurokiCai2011}.

In an observational study the situation is different. Since treatment
exchangeability is assumed only conditional on \(S\), ignoring the covariate
altogether would not in general justify the use of
\(\Pr(Y\in\Omega_0\mid X=0)\) as the counterfactual control probability for
the treated population. The appropriate quantity is instead
\(p_0^{[1]}\), obtained by standardization as in
\eqref{eq:p01_standardization}.

If the stratum-specific information is ignored after this standardization,
the same Fr\'echet argument used for the basic bounds gives
\begin{equation}
    \frac{
        \max\bigl\{
            0,\,p_0^{[1]}+\Pr(Y\in\Omega_1\mid X=1)-1
        \bigr\}
    }{
        \Pr(Y\in\Omega_1\mid X=1)
    }
    \leq
    \pc(\Omega_0,\Omega_1)
    \leq
    \min\left\{
        1,\,
        \frac{
            p_0^{[1]}
        }{
            \Pr(Y\in\Omega_1\mid X=1)
        }
    \right\}.
    \label{eq:standardized_basic_bounds}
\end{equation}

The covariate-adjusted bounds in \eqref{eq:covariate_bounds} are always at
least as informative as those in \eqref{eq:standardized_basic_bounds}. Indeed, since the positive part function $z\longmapsto\max\{0,z\}$
is convex, Jensen's inequality gives
\[
\begin{aligned}
&\sum_{s\in\mathcal{S}}
    \max\{0,p_0(s)+p_1(s)-1\}
    \Pr(S=s\mid X=1)
\\
&\qquad\geq
    \max\bigl\{
        0,\,
        p_0^{[1]}+\Pr(Y\in\Omega_1\mid X=1)-1
    \bigr\}.
\end{aligned}
\]

Similarly, the minimum function is concave. Hence,
\[
\begin{aligned}
&\sum_{s\in\mathcal{S}}
    \min\{p_0(s),p_1(s)\}
    \Pr(S=s\mid X=1)
\\
&\qquad\leq
    \min\bigl\{
        p_0^{[1]},\,
        \Pr(Y\in\Omega_1\mid X=1)
    \bigr\}.
\end{aligned}
\]

It follows that using the covariate information can only preserve or narrow the
resulting interval.

Under randomization the bounds in
\eqref{eq:standardized_basic_bounds} coincide with
\([L_{\mathrm{basic}},U_{\mathrm{basic}}]\), so that
\[
    L_S\geq L_{\mathrm{basic}},
    \qquad
    U_S\leq U_{\mathrm{basic}}.
\]

In an observational study the same comparison is valid only after the
counterfactual control probability has been standardized to the treated
population. Ignoring \(S\) altogether, instead, may lead to invalid and
potentially seriously misleading bounds, since unconditional exchangeability
is not guaranteed
\cite{MusioDawid2025BiasedData}.

\section{Complete mediation}
\label{sec:complete_mediation}

\begin{figure}[ht]
\centering
\begin{tikzpicture}[
    node distance=2.3cm,
    var/.style={circle, draw, minimum size=8mm},
    arrow/.style={-{Latex[length=2mm]}, thick}
]
\node[var] (X) {\(X\)};
\node[var, right=of X] (M) {\(M\)};
\node[var, right=of M] (Y) {\(Y\)};

\draw[arrow] (X) -- (M);
\draw[arrow] (M) -- (Y);
\end{tikzpicture}

\caption{Complete mediation of the effect of \(X\) on \(Y\) through the
binary mediator \(M\).}
\label{fig:complete_mediation}
\end{figure}
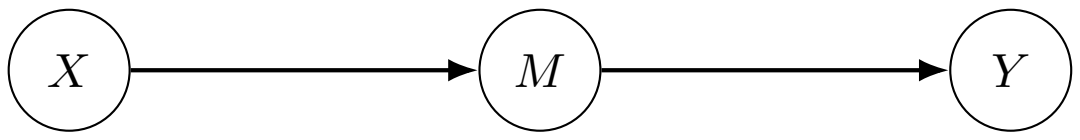

We now consider the causal structure in which the effect of the binary
treatment \(X\) on the outcome \(Y\) is entirely transmitted
through a binary intermediate variable \(M\). The corresponding causal
pathway is shown in Figure~\ref{fig:complete_mediation}
\cite{DawidHumphreysMusio2024,DawidMurtasMusio2016}.

To formalize this model, let \(M(x)\) denote the mediator value
under an intervention setting treatment to \(x\), and let \(Y^\ast(m)\)
denote the outcome response when the mediator is set to \(m\), for
\(x,m\in\{0,1\}\). 

\medskip

The potential outcome under an intervention on \(X\) is the composition
\begin{equation}
    Y(x):=Y^\ast\bigl(M(x)\bigr),
    \qquad x\in\{0,1\}.
    \label{eq:cm_composition}
\end{equation}
Thus, setting \(X\leftarrow x\) first determines the mediator value \(M(x)\),
and the outcome is then obtained through the response \(Y^\ast(\cdot)\) to
that value.

Complete mediation requires a strong individual-level exclusion restriction.
If the mediator is held at a fixed value, changing treatment does not change
the individual's outcome. In the more general notation \(Y(x,m)\), denoting the potential
outcome under a joint intervention setting treatment to \(x\) and
the mediator to \(m\), this restriction is expressed as
\begin{equation*}
    Y(x,m)=Y^\ast(m),
    \qquad x,m\in\{0,1\}.
\end{equation*}

Consistency requires the observed mediator and outcome to agree with their
corresponding potential responses:
\[
    M=M(X),
    \qquad
    Y=Y^\ast(M)=Y(X,M).
\]

Within this model, the relevant response vectors are
\[
    \mathbf{M}:=(M(0),M(1)),
    \qquad
    \mathbf{Y}^\ast:=(Y^\ast(0),Y^\ast(1)).
\]
We impose two distinct independence assumptions. First, treatment
exchangeability requires
\[
    X\,\cip\,(\mathbf{M},\mathbf{Y}^\ast).
\]
Hence, treatment assignment is independent of the mediator and outcome
response vectors jointly. By composition, this condition also implies
\(X\cip\bY\).

Second, we assume independence between the two causal response mechanisms:
\[
    \mathbf{M}\,\cip\,\mathbf{Y}^\ast.
\]

This is a substantive cross-world independence assumption between the mediator and outcome response vectors, as it relates potential responses defined under different intervention regimes.

For identification from data on \(X\), \(M\) and \(Y\), we require
\[
    \Pr(X=x)>0,
    \qquad
    \Pr(M=m)>0,
    \qquad x,m\in\{0,1\},
\]
together with
\[
    \Pr(Y\in\Omega_1\mid X=1)>0,
\]
so that the Probability of Causation is well defined.

We can then identify the marginal distributions needed for the analysis.
Define the joint mediator-response probabilities by
\[
    m_{ab}:=\Pr(M(0)=a,M(1)=b),
    \qquad a,b\in\{0,1\}.
\]
Although these joint probabilities are not generally identified,
treatment exchangeability and consistency identify their marginals:
\[
\begin{aligned}
    m_{a+}
    &:=\Pr(M(0)=a)=\Pr(M=a\mid X=0),\\
    m_{+b}
    &:=\Pr(M(1)=b)=\Pr(M=b\mid X=1).
\end{aligned}
\]
The plus sign indicates summation over the corresponding index.
For the outcome responses, the two independence assumptions imply
\(\mathbf{Y}^\ast\cip(X,\mathbf{M})\), and hence
\(\mathbf{Y}^\ast\cip M\), since \(M=M(X)\).
Consistency and mediator positivity then give, for every measurable set
\(B\subseteq\mathcal{Y}\),
\[
    \Pr(Y^\ast(m)\in B)=\Pr(Y\in B\mid M=m),
    \qquad m\in\{0,1\}.
\]

Thus, the response distribuition at mediator level \(m\) is identified
from the observed outcome distribution among individuals with \(M=m\).
The marginal distribution of \(Y(x)\) follows by partitioning over
the possible values of \(M(x)\). Using composition and independence
between the two response mechanisms,

\begin{equation}
\begin{aligned}
    \Pr(Y(x)\in B)
    &=
    \sum_{m\in\{0,1\}}
    \Pr(Y^\ast(m)\in B)\Pr(M(x)=m)\\
    &=
    \sum_{m\in\{0,1\}}
    \Pr(Y\in B\mid M=m)\Pr(M=m\mid X=x).
\end{aligned}
\label{eq:cm_total_response_marginals}
\end{equation}

This identity remains valid when a mediator level has zero probability
under one treatment level: its contribution to the sum is then zero.

The complete mediation assumptions also imply a restriction on
the observed distribution. Since \(Y=Y^\ast(M)\) and
\(\mathbf Y^\ast\cip(X,\mathbf M)\), we have, for every measurable set
\(B\subseteq\mathcal{Y}\),
\[
    \Pr(Y^\ast(m)\in B)=\Pr(Y\in B\mid X=x,M=m),
\]
whenever the conditioning event has positive probability.
This expression does not depend on \(x\). Hence,
\[
    \Pr(Y\in B\mid X=0,M=m)
    =
    \Pr(Y\in B\mid X=1,M=m),
\]
for mediator levels \(m\) represented in both treatment groups.
Thus \(Y\cip X\mid M\). This observable condition is required
by the complete mediation model, but does not itself establish
the individual-level exclusion restriction or independence
between the two response mechanisms.

\subsection{Decomposition of the Probability of Causation}
\label{subsec:cm_pc}

We now return to the Probability of Causation for a fixed counterfactual contrast \((\Omega_0,\Omega_1)\), which under treatment exchangeability is expressed in \eqref{eq:PC_ratio} as
\[
    \pc(\Omega_0,\Omega_1)
    =
    \frac{
        \Pr\bigl(
            Y(0)\in\Omega_0,\,
            Y(1)\in\Omega_1
        \bigr)
    }{
        \Pr(Y(1)\in\Omega_1)
    }.
\]
The complete mediation structure allows these quantities to be expressed in terms of the mediator and outcome response mechanisms.

For \(m\in\{0,1\}\), define
\begin{equation*}
    p_0^\ast(m):=\Pr(Y^\ast(m)\in\Omega_0),
    \qquad
    p_1^\ast(m):=\Pr(Y^\ast(m)\in\Omega_1).
\end{equation*}
The subscript indicates the corresponding outcome set, while the argument
\(m\) specifies the mediator level. By the identification results,
\[
    p_0^\ast(m)=\Pr(Y\in\Omega_0\mid M=m),
    \qquad
    p_1^\ast(m)=\Pr(Y\in\Omega_1\mid M=m).
\]

It remains to characterize the joint probability in the numerator of PC using the complete mediation structure. Define
\begin{equation*}
\begin{aligned}
    S_{01}
    &:=
    \Pr\bigl(
        Y^\ast(0)\in\Omega_0,\,
        Y^\ast(1)\in\Omega_1
    \bigr),\\
    S_{10}
    &:=
    \Pr\bigl(
        Y^\ast(0)\in\Omega_1,\,
        Y^\ast(1)\in\Omega_0
    \bigr).
\end{aligned}
\end{equation*}

To decompose the numerator, we condition on the four possible configurations
of \((M(0),M(1))\). Since \(Y(0)=Y^\ast(M(0))\) and \(Y(1)=Y^\ast(M(1))\), 
we have
\begin{equation*}
\begin{aligned}
&\Pr\bigl(
    Y(0)\in\Omega_0,\,
    Y(1)\in\Omega_1
\bigr)
\\
&\quad=
\sum_{a,b\in\{0,1\}}
\Pr\bigl(
    M(0)=a,\,
    M(1)=b,\,
    Y^\ast(a)\in\Omega_0,\,
    Y^\ast(b)\in\Omega_1
\bigr)
\\
&\quad=
\sum_{a,b\in\{0,1\}}
m_{ab}\,
\Pr\bigl(
    Y^\ast(a)\in\Omega_0,\,
    Y^\ast(b)\in\Omega_1
\bigr),
\end{aligned}
\end{equation*}
where the second equality follows from
\(\mathbf{M}\cip\mathbf{Y}^\ast\).

When \(a=b\), the same response \(Y^\ast(a)\) would have to belong to both
\(\Omega_0\) and \(\Omega_1\). Since
\(\Omega_0\cap\Omega_1=\varnothing\), the configurations
\((a,b)=(0,0)\) and \((1,1)\) therefore make no contribution.
Only the two mediator switching configurations remain, giving
\begin{equation*}
    \Pr\bigl(
        Y(0)\in\Omega_0,\,
        Y(1)\in\Omega_1
    \bigr)
    =
    m_{01}S_{01}+m_{10}S_{10}.
\end{equation*}
Consequently, the Probability of Causation under complete mediation can be
written as
\begin{equation}
    \pc(\Omega_0,\Omega_1)
    =
    \frac{
        m_{01}S_{01}+m_{10}S_{10}
    }{
        \Pr(Y(1)\in\Omega_1)
    }
    .
    \label{eq:cm_pc_decomposition}
\end{equation}

The quantities \(m_{01}\), \(m_{10}\), \(S_{01}\), and \(S_{10}\) are not
generally identified from their marginals. The next subsection derives their
compatible bounds and, from them, sharp bounds for
\(\pc(\Omega_0,\Omega_1)\).

\subsection{Sharp bounds for PC under complete mediation}
\label{subsec:cm_bounds}
The representation in \eqref{eq:cm_pc_decomposition} involves the four quantities \(m_{01}\), \(m_{10}\), \(S_{01}\), and \(S_{10}\). Their marginals are identified, but the corresponding joint probabilities are not. The Fréchet inequalities provide bounds for each component \cite{DawidMurtasMusio2016,DawidMusioMurtas2017}. To obtain sharp bounds on PC, we show that the component extrema determining its endpoints can be attained simultaneously. 
For the outcome response probabilities,
\begin{equation}
\begin{aligned}
    L_{S_{01}}
    &:=
    \max\{0,p_0^\ast(0)+p_1^\ast(1)-1\}
    \leq S_{01}\\
    &\leq
    \min\{p_0^\ast(0),p_1^\ast(1)\}
    =:
    U_{S_{01}},
\end{aligned}
\label{eq:cm_S01_bounds}
\end{equation}
and
\begin{equation}
\begin{aligned}
    L_{S_{10}}
    &:=
    \max\{0,p_1^\ast(0)+p_0^\ast(1)-1\}
    \leq S_{10}\\
    &\leq
    \min\{p_1^\ast(0),p_0^\ast(1)\}
    =:
    U_{S_{10}}.
\end{aligned}
\label{eq:cm_S10_bounds}
\end{equation}

The mediator switching probabilities are similarly bounded by
\begin{equation}
\begin{aligned}
    m_{01}^{\min}
    &:=
    \max\{0,m_{0+}+m_{+1}-1\},
    &
    m_{01}^{\max}
    &:=
    \min\{m_{0+},m_{+1}\},\\
    m_{10}^{\min}
    &:=
    \max\{0,m_{1+}+m_{+0}-1\},
    &
    m_{10}^{\max}
    &:=
    \min\{m_{1+},m_{+0}\}.
\end{aligned}
\label{eq:cm_mediator_component_bounds}
\end{equation}

The compatibility of these bounds follows directly
from the joint distribution of \((M(0),M(1))\). Once the identified margins
are fixed, there is only one free parameter. Taking $t:=m_{01}$,
the corresponding \(2\times2\) table can be written as
\[
\begin{array}{c|cc|c}
    & M(1)=0 & M(1)=1 & \text{ Total}\\
    \hline
    M(0)=0
    & m_{0+}-t
    & t
    & m_{0+}\\
    M(0)=1
    & m_{+0}-m_{0+}+t \quad
    & m_{+1}-t
    & m_{1+}\\
    \hline
    \text{Total}
    & m_{+0}
    & m_{+1}
    & 1
\end{array}
\]

\medskip

As \(t\) varies over $ m_{01}^{\min}\leq t\leq m_{01}^{\max},$
the two switching probabilities increase together, and therefore attain their lower and upper endpoints simultaneously.

\medskip

For \(S_{01}\) and \(S_{10}\), more care is required. These probabilities are two cells of the same joint distribution of \((Y^\ast(0),Y^\ast(1))\), so their attainable values are constrained jointly. 
For the bounds on PC, however, it is sufficient to establish that the two lower endpoints, and likewise the two upper endpoints, can be attained together.

\medskip
\medskip

\noindent\textbf{Lemma (Compatibility of the outcome response bounds).}

For fixed marginal distributions of \(Y^\ast(0)\) and \(Y^\ast(1)\),
there exists a joint distribution preserving these marginals for which
\(S_{01}\) and \(S_{10}\) simultaneously attain their lower endpoints
\(L_{S_{01}}\) and \(L_{S_{10}}\). Likewise, there exists a joint
distribution with the same prescribed marginals for which they
simultaneously attain their upper endpoints
\(U_{S_{01}}\) and \(U_{S_{10}}\).

\medskip
\begin{proof}
Let \(Z\sim\operatorname{Unif}(0,1)\). For the lower endpoints
define, for each \(m\in\{0,1\}\),
\[
    \{Y^\ast(m)\in\Omega_0\}:=\{Z\leq p_0^\ast(m)\},
    \qquad
    \{Y^\ast(m)\in\Omega_1\}:=\{Z>1-p_1^\ast(m)\},
\]
with membership in \(\Omega_R\) determined by the remaining
values of \(Z\). By the uniformity of \(Z\), the probabilities
assigned to \(\Omega_0\), \(\Omega_1\), and \(\Omega_R\) are
\(p_0^\ast(m)\), \(p_1^\ast(m)\), and
\(1-p_0^\ast(m)-p_1^\ast(m)\), respectively.
Thus, the prescribed marginal probabilities of the three outcome
sets are preserved.

For both mediator levels, the event for \(\Omega_0\) contains
the smallest values of \(Z\), while the event for \(\Omega_1\)
contains the largest. The intersections defining \(S_{01}\)
and \(S_{10}\) therefore give
\[
\begin{aligned}
    S_{01}
    &=\Pr\bigl(1-p_1^\ast(1)<Z\leq p_0^\ast(0)\bigr)
      =L_{S_{01}},\\
    S_{10}
    &=\Pr\bigl(1-p_1^\ast(0)<Z\leq p_0^\ast(1)\bigr)
      =L_{S_{10}}.
\end{aligned}
\]
An intersection is empty whenever its lower threshold is at
least as large as its upper threshold, so this construction
also covers the case in which both lower endpoints are zero.

For the upper endpoints, retain the same events for \(Y^\ast(0)\)
and reverse the arrangement for \(Y^\ast(1)\):
\[
    \{Y^\ast(1)\in\Omega_1\}:=\{Z\leq p_1^\ast(1)\},
    \qquad
    \{Y^\ast(1)\in\Omega_0\}:=\{Z>1-p_0^\ast(1)\}.
\]
The two events defining \(S_{01}\) now both contain the smallest
values of \(Z\), while those defining \(S_{10}\) both contain
the largest. In each pair, the events are nested, giving
\[
\begin{aligned}
    S_{01}
    &=\Pr\bigl(Z\leq\min\{p_0^\ast(0),p_1^\ast(1)\}\bigr)
      =U_{S_{01}},\\
    S_{10}
    &=\Pr\bigl(Z>1-\min\{p_1^\ast(0),p_0^\ast(1)\}\bigr)
      =U_{S_{10}}.
\end{aligned}
\]
Within each construction, the same \(Z\) determines both
responses, so the two lower endpoints, and likewise the two
upper endpoints, are attained simultaneously.

In both constructions, once the outcome set has been determined,
the specific value of each \(Y^\ast(m)\) can be chosen according
to its prescribed distribution within that set. This preserves
the full marginal distributions of \(Y^\ast(0)\) and \(Y^\ast(1)\).
\qed
\end{proof}

\medskip

Combining the mediator bounds with the compatibility result above yields sharp bounds for PC.

\medskip
\medskip

\noindent\textbf{Theorem (Sharp identification under complete mediation).}

Fix an observed distribution of \((X,M,Y)\) compatible with the
complete mediation model and its positivity conditions. For a fixed
counterfactual contrast \((\Omega_0,\Omega_1)\), let
\(\mathcal I_{CM}(\Omega_0,\Omega_1)\) denote the set of PC values
compatible with these assumptions and the observed distribution.
Then
\begin{equation}
    \mathcal I_{CM}(\Omega_0,\Omega_1)
    =
    [L_{CM},U_{CM}],
    \label{eq:cm_identification_interval}
\end{equation}
where
\begin{equation}
\begin{aligned}
    L_{CM}
    &=
    \frac{
        m_{01}^{\min}L_{S_{01}}
        +
        m_{10}^{\min}L_{S_{10}}
    }{
        \Pr(Y\in\Omega_1\mid X=1)
    },\\
    U_{CM}
    &=
    \frac{
        m_{01}^{\max}U_{S_{01}}
        +
        m_{10}^{\max}U_{S_{10}}
    }{
        \Pr(Y\in\Omega_1\mid X=1)
    }.
\end{aligned}
\label{eq:cm_sharp_bounds}
\end{equation}

\begin{proof}
All factors in the numerator of \eqref{eq:cm_pc_decomposition} are
nonnegative. Thus, combining the lower endpoints of all components, and similarly their upper endpoints, yields
\[
    L_{CM}\leq \pc(\Omega_0,\Omega_1)\leq U_{CM}.
\]

To attain \(L_{CM}\), choose the mediator table at
\(t=m_{01}^{\min}\), so that both mediator switching probabilities
are at their lower endpoints. Independently, choose the outcome
response distribution attaining \(L_{S_{01}}\) and \(L_{S_{10}}\)
together, as established by the lemma. By the assumed independence of the two response mechanisms $\mathbf{M}\,\cip\,\mathbf{Y}^\ast,$ these two configurations can be combined giving \(L_{CM}\).
Analogously, taking \(t=m_{01}^{\max}\) together with the two outcome upper endpoints gives \(U_{CM}\).

We now show that PC can attain any value between \(L_{CM}\) and
\(U_{CM}\). Let \(\mu_L,\mu_U\) denote the mediator response
distributions used to attain the lower and upper bounds, and
let \(\nu_L,\nu_U\) denote the corresponding outcome response
distributions. For \(\lambda\in[0,1]\), define
\[
    \mu_\lambda=(1-\lambda)\mu_L+\lambda\mu_U,
    \qquad
    \nu_\lambda=(1-\lambda)\nu_L+\lambda\nu_U.
\]
Each mixture preserves its prescribed marginals. The two resulting
distributions are then combined independently, preserving the
assumed independence between the mediator and outcome response
mechanisms.

The resulting numerator of PC is
\[
    m_{01}(\lambda)S_{01}(\lambda)
    +m_{10}(\lambda)S_{10}(\lambda),
\]
where the mediator probabilities are computed under
\(\mu_\lambda\) and the outcome response probabilities under
\(\nu_\lambda\). Each factor is affine in \(\lambda\).
Since the denominator is fixed and positive, PC is continuous
in \(\lambda\), equals \(L_{CM}\) at \(\lambda=0\) and
\(U_{CM}\) at \(\lambda=1\), and therefore attains every
value between them. Therefore,

\[ \mathcal I_{CM}(\Omega_0,\Omega_1) = [L_{CM},U_{CM}] \]

is the sharp identification region for PC under complete mediation.

Finally,
\[
    m_{01}^{\max}U_{S_{01}}
    +m_{10}^{\max}U_{S_{10}}
    \leq
    m_{+1}p_1^\ast(1)+m_{+0}p_1^\ast(0)
    =
    \Pr(Y\in\Omega_1\mid X=1).
\]
Hence \(U_{CM}\leq1\), and no outer truncation at \(1\) is required.
\qed
\end{proof}

\subsection{Comparison with the basic bounds and residual outcome mass}
\label{subsec:cm_comparison}

We now compare the sharp bounds under complete mediation with the basic
bounds for the same counterfactual contrast. Define the residual outcome
masses
\begin{equation*}
    R_m
    :=    \Pr(Y^\ast(m)\in\Omega_R) =
    1-p_0^\ast(m)-p_1^\ast(m)
    ,
    \qquad m\in\{0,1\}.
\end{equation*}

Thus \(R_m\) is the probability assigned, under mediator level \(m\), to
outcomes outside \(\Omega_0\cup\Omega_1\).
For convenience, let
\begin{equation*}
    k:=m_{+1}-m_{1+}=m_{0+}-m_{+0}.
\end{equation*}
Since
\[
    m_{0+}+m_{+1}-1=k,
    \qquad
    m_{1+}+m_{+0}-1=-k,
\]
the Fréchet lower bounds in
\eqref{eq:cm_mediator_component_bounds} can be written as
\begin{equation*}
    m_{01}^{\min}=[k]_+,
    \qquad
    m_{10}^{\min}=[-k]_+,
\end{equation*}
where \([z]_+:=\max\{0,z\}\). Thus the sign of \(k\) determines which
mediator switching probability can have a positive lower bound.

Let \(N^L_{CM}\) and \(N^L_{\mathrm{basic}}\) denote the numerators appearing in the complete mediation and basic lower bounds for PC, respectively. Their common positive
denominator is \(\Pr(Y\in\Omega_1\mid X=1)\). Using these expressions in \eqref{eq:cm_sharp_bounds},
\begin{equation*}
    N^L_{CM}
    =
    [k]_+L_{S_{01}}
    +
    [-k]_+L_{S_{10}}
    =
    \begin{cases}
        kL_{S_{01}}, & k\geq0,\\[1mm]
        (-k)L_{S_{10}}, & k<0.
    \end{cases}
\end{equation*}

For the basic lower bound, the marginal probabilities are obtained by applying the decomposition in \eqref{eq:cm_total_response_marginals} to the events \(Y(0)\in\Omega_0\) and \(Y(1)\in\Omega_1\):
\begin{equation*}
\begin{aligned}
    \Pr(Y(0)\in\Omega_0)
    &=
    m_{0+}p_0^\ast(0)+m_{1+}p_0^\ast(1),\\
    \Pr(Y(1)\in\Omega_1)
    &=
    m_{+0}p_1^\ast(0)+m_{+1}p_1^\ast(1).
\end{aligned}
\end{equation*}
The numerator of the basic lower bound is therefore
\begin{equation*}
\begin{aligned}
    N^L_{\mathrm{basic}}
    =
    \Big[
        &m_{0+}p_0^\ast(0)
        +m_{1+}p_0^\ast(1)\\
        &+m_{+0}p_1^\ast(0)
        +m_{+1}p_1^\ast(1)-1
    \Big]_+.
\end{aligned}
\end{equation*}

Consider first \(k\geq0\). Since
\[
    m_{0+}=m_{+0}+k,
    \qquad
    m_{+1}=m_{1+}+k,
\]
the expression inside the positive part above becomes
\[
\begin{aligned}
    &k\{p_0^\ast(0)+p_1^\ast(1)\}\\
    &\quad
    +m_{+0}\{p_0^\ast(0)+p_1^\ast(0)\}
    +m_{1+}\{p_0^\ast(1)+p_1^\ast(1)\}-1.
\end{aligned}
\]
Using
\[
    p_0^\ast(0)+p_1^\ast(0)=1-R_0,
    \qquad
    p_0^\ast(1)+p_1^\ast(1)=1-R_1,
\]
and \(m_{+0}+m_{1+}=1-k\), this reduces to
\[
    k\{p_0^\ast(0)+p_1^\ast(1)-1\}
    -m_{+0}R_0-m_{1+}R_1.
\]
Hence
\begin{equation*}
\begin{aligned}
    N^L_{CM}
    &=k[p_0^\ast(0)+p_1^\ast(1)-1]_+,\\
    N^L_{\mathrm{basic}}
    &=
    \big[
        k\{p_0^\ast(0)+p_1^\ast(1)-1\}
        -m_{+0}R_0-m_{1+}R_1
    \big]_+.
\end{aligned}
\end{equation*}

Since \(k\geq0\) and the residual terms are nonnegative, replacing
\(p_0^\ast(0)+p_1^\ast(1)-1\) by its positive part does not change the
outer positive part. Therefore,

\begin{equation}
    N^L_{\mathrm{basic}}
    =
    [N^L_{CM}-m_{+0}R_0-m_{1+}R_1]_+.
\label{eq:cm_lower_comparison_positive}
\end{equation}
For \(k<0\),
\[
    N^L_{CM}
    =
    (-k)[p_1^\ast(0)+p_0^\ast(1)-1]_+,
\]
and the analogous argument gives
\begin{equation}
    N^L_{\mathrm{basic}}
    =
    [N^L_{CM}-m_{0+}R_0-m_{+1}R_1]_+.
    \label{eq:cm_lower_comparison_negative}
\end{equation}

Equations~\eqref{eq:cm_lower_comparison_positive} and
\eqref{eq:cm_lower_comparison_negative} make the comparison immediate.
In either case, the basic numerator is obtained from the complete
mediation numerator by subtracting nonnegative terms before taking the
positive part. Hence
\begin{equation}
    L_{\mathrm{basic}}
    \leq
    L_{CM}.
    \label{eq:cm_lower_dominance}
\end{equation}

These expressions also quantify the improvement. Let \(D_R\)
denote the weighted residual mass appearing in
\eqref{eq:cm_lower_comparison_positive} and
\eqref{eq:cm_lower_comparison_negative}:
\[
    D_R:=
    \begin{cases}
        m_{+0}R_0+m_{1+}R_1, & k\geq0,\\
        m_{0+}R_0+m_{+1}R_1, & k<0.
    \end{cases}
\]

Since \(N^L_{\mathrm{basic}}=[N^L_{CM}-D_R]_+\),
with both \(N^L_{CM}\) and \(D_R\) nonnegative, we obtain
\[
    L_{CM}-L_{\mathrm{basic}}
    =
    \frac{\min\{N^L_{CM},D_R\}}
    {\Pr(Y\in\Omega_1\mid X=1)}.
\]

Hence \(L_{CM}>L_{\mathrm{basic}}\) if and only if
\(N^L_{CM}>0\) and \(D_R>0\). Positive residual mass alone
is therefore not sufficient: the complete mediation lower
numerator must be positive, and the residual mass must enter
the comparison with positive weight.

For an exhaustive contrast, \(\Omega_0\cup\Omega_1=\mathcal Y\), so
\(R_0=R_1=0\) and the two lower bounds coincide. This includes the
binary outcome case, where every pair of disjoint nonempty outcome
sets is exhaustive. The ordinal threshold contrasts considered by
Sun, Shi and Zhao \cite{SunShiZhao2025} are exhaustive as well, so
their equality of the basic and mediated lower bounds is recovered
as a special case.

The main difference in the present setting is that non-exhaustive
contrasts are also allowed, leaving outcome values in the residual
set \(\Omega_R\). Positive probability on these residual values is
what makes a strict improvment of the complete mediation lower
bound possible.

The upper bound is also no larger than its basic counterpart. Indeed,
\[
\begin{aligned}
    &m_{01}^{\max}U_{S_{01}}
    +m_{10}^{\max}U_{S_{10}}\\
    &\qquad\leq
    m_{0+}p_0^\ast(0)
    +m_{1+}p_0^\ast(1)
    =
    \Pr(Y(0)\in\Omega_0).
\end{aligned}
\]
Together with \(U_{CM}\leq1\), established in
Section~\ref{subsec:cm_bounds}, this gives
\[
    U_{CM}
    \leq
    \min\left\{
        1,\,
        \frac{\Pr(Y(0)\in\Omega_0)}
             {\Pr(Y(1)\in\Omega_1)}
    \right\}
    =
    U_{\mathrm{basic}}.
\]
Consequently,
\begin{equation}
    [L_{CM},U_{CM}]
    \subseteq
    [L_{\mathrm{basic}},U_{\mathrm{basic}}].
    \label{eq:cm_basic_comparison}
\end{equation}

\paragraph{A numerical illustration.}

Suppose that \(m_{1+}=0.2\) and \(m_{+1}=0.8\), so that
\(m_{0+}=0.8\), \(m_{+0}=0.2\), and \(k=m_{+1}-m_{1+}=0.6\).
Let the outcome response probabilities be
\[
    p_0^\ast(0)=0.8,\quad p_1^\ast(0)=0.1,\qquad
    p_0^\ast(1)=0.1,\quad p_1^\ast(1)=0.8.
\]
Both mediator levels therefore assign residual probability
\(R_0=R_1=0.1\) to outcomes outside the contrast.

By \eqref{eq:cm_total_response_marginals} and treatment
exchangeability, the probabilities entering the basic bounds are
\[
\begin{aligned}
    \Pr(Y\in\Omega_0\mid X=0)
    &=m_{0+}p_0^\ast(0)+m_{1+}p_0^\ast(1)\\
    &=0.8\times0.8+0.2\times0.1=0.66,\\
    \Pr(Y\in\Omega_1\mid X=1)
    &=m_{+0}p_1^\ast(0)+m_{+1}p_1^\ast(1)\\
    &=0.2\times0.1+0.8\times0.8=0.66.
\end{aligned}
\]
Thus the common denominator of PC is \(0.66\), and the basic
lower numerator is
\[
    N^L_{\mathrm{basic}}
    =[0.66+0.66-1]_+
    =0.32.
\]
The basic lower bound in \eqref{eq:basic_bounds} is therefore
\(L_{\mathrm{basic}}=0.32/0.66\approx0.485\).

For complete mediation, the mediator component bounds in
\eqref{eq:cm_mediator_component_bounds} give
\[
\begin{aligned}
    m_{01}^{\min}
    &=[m_{0+}+m_{+1}-1]_+
      =[0.8+0.8-1]_+=0.6,\\
    m_{10}^{\min}
    &=[m_{1+}+m_{+0}-1]_+
      =[0.2+0.2-1]_+=0.
\end{aligned}
\]
The corresponding lower outcome response bounds are
\(L_{S_{01}}=[0.8+0.8-1]_+=0.6\) and
\(L_{S_{10}}=[0.1+0.1-1]_+=0\). Hence
\[
    N^L_{CM}
    =m_{01}^{\min}L_{S_{01}}
      +m_{10}^{\min}L_{S_{10}}
    =0.6\times0.6+0\times0
    =0.36,
\]
and \eqref{eq:cm_sharp_bounds} gives
\(L_{CM}=0.36/0.66\approx0.545\).

The difference between the lower numerators is accounted for
by the weighted residual mass
\[
    D_R=m_{+0}R_0+m_{1+}R_1
       =0.2\times0.1+0.2\times0.1
       =0.04,
\]
in agreement with
\(N^L_{\mathrm{basic}}=[N^L_{CM}-D_R]_+
=[0.36-0.04]_+=0.32\).
For the upper bounds, the basic expression gives
\(U_{\mathrm{basic}}=\min\{1,0.66/0.66\}=1\).
Under complete mediation,
\(m_{01}^{\max}=\min\{0.8,0.8\}=0.8\) and
\(m_{10}^{\max}=\min\{0.2,0.2\}=0.2\), while
\(U_{S_{01}}=\min\{0.8,0.8\}=0.8\) and
\(U_{S_{10}}=\min\{0.1,0.1\}=0.1\). Consequently,
\[
    U_{CM}
    =
    \frac{m_{01}^{\max}U_{S_{01}}
          +m_{10}^{\max}U_{S_{10}}}{0.66}
    =
    \frac{0.8\times0.8+0.2\times0.1}{0.66}
    =1.
\]

The upper bound is unchanged, but the additional mediation
information raises the lower bound from approximately \(0.485\)
to \(0.545\). Under the model assumptions, this establishes
\(\pc>0.5\), satisfying the \emph{balance of probabilities}
criterion discussed in Section~\ref{sec:basic_bounds}.
The basic bounds alone are inconclusive with respect to this
criterion, since they allow values of PC both below and above
\(0.5\).

\subsection{A schematic case analysis of the complete mediation bounds}
\label{subsec:cm_case_analysis}

The preceding results can be summarized according to the mediator
shift and the outcome response probabilities.

\paragraph{The lower bound.}
In terms of the residual masses,
\[
\begin{aligned}
    L_{S_{01}}
    &=[p_1^\ast(1)-p_1^\ast(0)-R_0]_+,\\
    L_{S_{10}}
    &=[p_1^\ast(0)-p_1^\ast(1)-R_1]_+.
\end{aligned}
\]
Since \(L_{S_{01}}>0\) implies \(p_1^\ast(1)>p_1^\ast(0)\),
whereas \(L_{S_{10}}>0\) implies \(p_1^\ast(1)<p_1^\ast(0)\),
the two lower endpoints cannot both be positive. Together with the sign of \(k\), they
determine the numerator \(N^L_{CM}\) as shown in
Table~\ref{tab:cm_lower_cases}.

\begin{table}[ht]
\centering
\setlength{\tabcolsep}{14pt}
\begin{tabular}{c|ccc}
\hline
 & \(L_{S_{01}}>0\)
 & \(L_{S_{10}}>0\)
 & \(L_{S_{01}}=L_{S_{10}}=0\)\\
\hline
\(k\geq0\) & \(kL_{S_{01}}\) & \(0\) & \(0\)\\
\(k<0\)    & \(0\) & \((-k)L_{S_{10}}\) & \(0\)\\
\hline
\end{tabular}
\caption{The numerator \(N^L_{CM}\) of the lower bound, according
to the mediator shift \(k\) and the outcome response bounds.}
\label{tab:cm_lower_cases}
\end{table}
\vspace{-0.5cm}
A positive lower bound occurs exactly when \(k>0\) and \(L_{S_{01}}>0\), or when \(k<0\) and \(L_{S_{10}}>0\). In all other cases, both the complete mediation and basic lower bounds are zero. 
The marginal causal effect of treatment on the probability of membership
in \(\Omega_1\) is
\[
\begin{aligned}
    &\Pr(Y(1)\in\Omega_1)-\Pr(Y(0)\in\Omega_1)\\
    &\qquad=
    k\bigl\{p_1^\ast(1)-p_1^\ast(0)\bigr\}.
\end{aligned}
\]
In either of the two cases giving a positive lower bound, the two factors
on the right-hand side have the same sign. Therefore,
\[
    L_{CM}>0
    \quad\Longrightarrow\quad
    \Pr(Y(1)\in\Omega_1)>\Pr(Y(0)\in\Omega_1).
\]
Thus, a positive lower bound for PC under complete mediation can arise
only when treatment increases, at the population level, the probability
that the outcome belongs to \(\Omega_1\).

If \(R_0=R_1=0\), the implication becomes an equivalence:
\[
    L_{CM}>0
    \quad\Longleftrightarrow\quad
    \Pr(Y(1)\in\Omega_1)>\Pr(Y(0)\in\Omega_1).
\]
With positive residual mass, however, an increase in the probability of \(\Omega_1\) may be partly accounted for by outcome values in \(\Omega_R\), and therefore need not imply a positive lower bound for the specific contrast \((\Omega_0,\Omega_1)\).

\paragraph{The upper bound.}
Both outcome response components may contribute to the upper bound.
Write \(N_{CM}^{U}\) for its numerator. The mediator maxima give
\begin{equation*}
    N_{CM}^{U}
    =
    \begin{cases}
        m_{0+}U_{S_{01}}+m_{+0}U_{S_{10}},
        & m_{0+}\leq m_{+1},\\[1mm]
        m_{+1}U_{S_{01}}+m_{1+}U_{S_{10}},
        & m_{0+}>m_{+1}.
    \end{cases}
\end{equation*}
The outcome components are selected according to the comparisons
in Table~\ref{tab:cm_upper_cases}. Together, the two mediator cases
and the four outcome cases give the eight possible expressions for
the upper numerator.

\begin{table}[ht]
\centering
{\small
\setlength{\tabcolsep}{4pt}
\renewcommand{\arraystretch}{1.15}
\begin{tabular}{cc|cc}
\hline
\multicolumn{2}{c|}{Outcome margin comparisons}
 & \(U_{S_{01}}\) & \(U_{S_{10}}\)\\
\hline
\(p_0^\ast(0)\leq p_1^\ast(1)\)
 & \(p_1^\ast(0)\leq p_0^\ast(1)\)
 & \(p_0^\ast(0)\) & \(p_1^\ast(0)\)\\
\(p_0^\ast(0)\leq p_1^\ast(1)\)
 & \(p_1^\ast(0)>p_0^\ast(1)\)
 & \(p_0^\ast(0)\) & \(p_0^\ast(1)\)\\
\(p_0^\ast(0)>p_1^\ast(1)\)
 & \(p_1^\ast(0)\leq p_0^\ast(1)\)
 & \(p_1^\ast(1)\) & \(p_1^\ast(0)\)\\
\(p_0^\ast(0)>p_1^\ast(1)\)
 & \(p_1^\ast(0)>p_0^\ast(1)\)
 & \(p_1^\ast(1)\) & \(p_0^\ast(1)\)\\
\hline
\end{tabular}
}
\caption{The outcome response components entering the upper bound.}
\label{tab:cm_upper_cases}
\end{table}

\vspace{-0.5cm}
\section{Partial mediation}
\label{sec:partial_mediation}

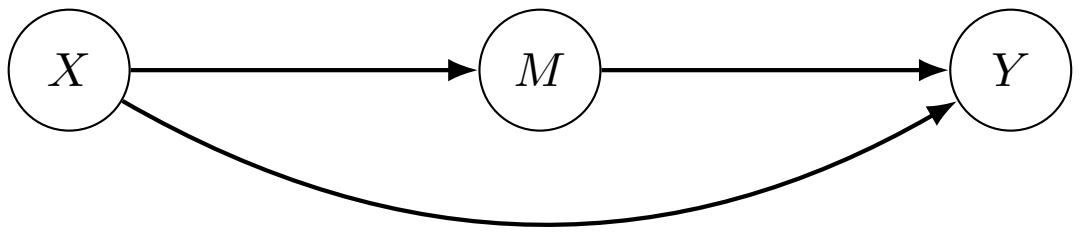
\begin{figure}[ht]
\centering
\begin{tikzpicture}[
    node distance=2.3cm,
    var/.style={circle, draw, minimum size=8mm},
    arrow/.style={-{Latex[length=2mm]}, thick}
]
\node[var] (X) {\(X\)};
\node[var, right=of X] (M) {\(M\)};
\node[var, right=of M] (Y) {\(Y\)};

\draw[arrow] (X) -- (M);
\draw[arrow] (M) -- (Y);
\draw[arrow] (X) to[bend right=30] (Y);
\end{tikzpicture}

\caption{Partial mediation, allowing both the pathway through \(M\)
and a direct effect of \(X\) on \(Y\).}
\label{fig:partial_mediation}
\end{figure}

We now allow treatment \(X\) to affect outcome \(Y\) both through
the binary mediator \(M\) and through a direct pathway. This is the
partial mediation setting, represented in
Figure~\ref{fig:partial_mediation}
\cite{MurtasDawidMusio2017Mediation, Wang2026Multivalued}. 

\subsection{Model and identification}
\label{subsec:partial_model}
Let \(M(x)\) denote the mediator value under an intervention setting
treatment to \(x\), and let \(Y(x,m)\) denote the outcome under a joint
intervention setting treatment to \(x\) and the mediator to \(m\), for
\(x,m\in\{0,1\}\). No restriction equating \(Y(0,m)\) and \(Y(1,m)\)
is imposed, so treatment may affect the outcome even when the mediator
is held fixed.

The potential outcome under an intervention on \(X\) is
\begin{equation}
    Y(x)=Y\bigl(x,M(x)\bigr),
    \qquad x\in\{0,1\}.
    \label{eq:partial_composition}
\end{equation}
Consistency requires
\[
    M=M(X),
    \qquad
    Y=Y(X,M),
\]
and, together with \eqref{eq:partial_composition}, gives \(Y=Y(X)\).

Define
\[
    \mathbf M=(M(0),M(1)),
    \qquad
    \mathbf Y=(Y(0),Y(1)).
\]
We assume treatment exchangeability,
\[
    X\,\cip\,\bigl(\mathbf M,\{Y(x,m)\}_{x,m}\bigr),
\]
and independence between the mediator and outcome response mechanisms,
\[
    \mathbf M\,\cip\,\{Y(x,m)\}_{x,m}.
\]
The latter assumption states that \(\mathbf M\) is independent of the
collection of the four potential outcomes \(Y(0,0)\), \(Y(0,1)\),
\(Y(1,0)\), and \(Y(1,1)\), taken jointly. Since each \(Y(x)\) is
defined by \eqref{eq:partial_composition} in terms of \(M(x)\) and
\(Y(x,m)\), treatment exchangeability also implies
\(X\cip\mathbf Y\).

To identify the outcome distribution under each joint intervention,
we require positivity of every treatment--mediator cell:
\[
    \Pr(X=x,M=m)>0,
    \qquad x,m\in\{0,1\}.
\]
This condition ensures that each combination of treatment and mediator
level is represented in the observed data.

Under consistency and the two independence assumptions, the four
joint-intervention outcome distributions are identified. For every
measurable set \(B\subseteq\mathcal Y\),
\begin{equation}
    \Pr(Y(x,m)\in B)
    =
    \Pr(Y\in B\mid X=x,M=m),
    \qquad x,m\in\{0,1\}.
    \label{eq:partial_identification}
\end{equation}

The treatment level remains in the conditioning set because, at a fixed
mediator level, \(Y(0,m)\) and \(Y(1,m)\) may have different
distributions.

Finally, partitioning over the possible values of \(M(x)\), using
independence between the two response mechanisms and the identification
results above, gives

\begin{equation}
\begin{aligned}
    \Pr(Y(x)\in B)
    &=
    \sum_{m\in\{0,1\}}
    \Pr(Y(x,m)\in B)\Pr(M(x)=m)\\
    &=
    \sum_{m\in\{0,1\}}
    \Pr(Y\in B\mid X=x,M=m)\Pr(M=m\mid X=x).
\end{aligned}
\label{eq:partial_total_response_marginals}
\end{equation}

Thus the marginal distributions of \(Y(0)\) and \(Y(1)\) are
identified under the partial mediation model.

\subsection{The Probability of Causation under partial mediation}
\label{subsec:partial_pc}

For a fixed counterfactual contrast \((\Omega_0,\Omega_1)\), with
\(\Pr(Y\in\Omega_1\mid X=1)>0\), treatment exchangeability gives
the representation of PC in \eqref{eq:PC_ratio}:
\begin{equation*}
    \pc(\Omega_0,\Omega_1)
    =
    \frac{
        \Pr\bigl(Y(0)\in\Omega_0,\,Y(1)\in\Omega_1\bigr)
    }{
        \Pr(Y(1)\in\Omega_1)
    }.
\end{equation*}

For \(a,b\in\{0,1\}\), define
\begin{equation}
\begin{aligned}
    P_{0a}(\Omega_0)
    &:=
    \Pr\bigl(Y(0,a)\in\Omega_0\bigr)
    =
    \Pr(Y\in\Omega_0\mid X=0,M=a),\\
    P_{1b}(\Omega_1)
    &:=
    \Pr\bigl(Y(1,b)\in\Omega_1\bigr)
    =
    \Pr(Y\in\Omega_1\mid X=1,M=b),
\end{aligned}
\label{eq:partial_response_probabilities}
\end{equation}
where identification follows from \eqref{eq:partial_identification}.
The two indices specify the treatment and mediator levels, while the
argument specifies the outcome set.

Using the mediator margins introduced in
Section~\ref{sec:complete_mediation}, and applying
\eqref{eq:partial_total_response_marginals} with \(B=\Omega_0\) and
\(B=\Omega_1\), gives
\begin{equation*}
\begin{aligned}
    \Pr(Y(0)\in\Omega_0)
    &=
    m_{0+}P_{00}(\Omega_0)+m_{1+}P_{01}(\Omega_0),\\
    \Pr(Y(1)\in\Omega_1)
    &=
    m_{+0}P_{10}(\Omega_1)+m_{+1}P_{11}(\Omega_1).
\end{aligned}
\end{equation*}

To express the joint probability in the numerator, define
\begin{equation}
    S_{ab}
    :=
    \Pr\bigl(Y(0,a)\in\Omega_0,\,Y(1,b)\in\Omega_1\bigr),
    \qquad a,b\in\{0,1\}.
    \label{eq:partial_joint_responses}
\end{equation}
Here \(a\) and \(b\) are the mediator levels under the two joint
interventions. The marginal probabilities associated with \(S_{ab}\)
are \(P_{0a}(\Omega_0)\) and \(P_{1b}(\Omega_1)\).

By composition, partitioning over the possible values of
\((M(0),M(1))\) and using
\(\mathbf M\cip\{Y(x,m)\}_{x,m}\) gives
\begin{equation*}
\begin{aligned}
    &\Pr\bigl(Y(0)\in\Omega_0,\,Y(1)\in\Omega_1\bigr)\\
    &\qquad=
    \sum_{a,b\in\{0,1\}}
    m_{ab}\,
    \Pr\bigl(Y(0,a)\in\Omega_0,\,Y(1,b)\in\Omega_1\bigr)\\
    &\qquad=
    \sum_{a,b\in\{0,1\}}m_{ab}S_{ab}.
\end{aligned}
\end{equation*}

Under complete mediation, the configurations \(M(0)=M(1)\) made
no contribution to this numerator. Under partial mediation, however,
an unchanged mediator does not imply an unchanged outcome. When
\(M(0)=M(1)=m\), the two potential outcomes are \(Y(0,m)\) and
\(Y(1,m)\), which may differ. Thus \(S_{00}\) and \(S_{11}\) need
not be zero, and all four mediator configurations may contribute.

Consequently,
\begin{equation}
    \pc(\Omega_0,\Omega_1)
    =
    \frac{
        m_{00}S_{00}+m_{01}S_{01}
        +m_{10}S_{10}+m_{11}S_{11}
    }{
        m_{+0}P_{10}(\Omega_1)+m_{+1}P_{11}(\Omega_1)
    }.
    \label{eq:partial_pc_decomposition}
\end{equation}
The denominator is identified, whereas the joint probabilities
\(m_{ab}\) and \(S_{ab}\) are generally not.
The next subsection derives sharp bounds for PC by varying the
joint response distributions while preserving their identified
marginals.

\subsection{Bounding PC with partial mediation}
\label{subsec:partial_bounds}

To bound PC, consider the possible values of the numerator in \eqref{eq:partial_pc_decomposition},
taking account of the constraints on both \(m_{ab}\) and \(S_{ab}\).

For each \(a,b\in\{0,1\}\), the Fr\'echet inequalities give
\begin{equation}
\begin{aligned}
    L_{S_{ab}}
    &:=
    [P_{0a}(\Omega_0)+P_{1b}(\Omega_1)-1]_+
    \leq S_{ab}\\
    &\leq
    \min\{P_{0a}(\Omega_0),P_{1b}(\Omega_1)\}
    =:
    U_{S_{ab}}.
\end{aligned}
\label{eq:partial_frechet}
\end{equation}
We first show that all four lower endpoints can be attained together,
and likewise all four upper endpoints.

\medskip
\noindent\textbf{Lemma (Simultaneous attainability of the outcome response bounds).}
Fix a counterfactual contrast \((\Omega_0,\Omega_1)\) and the marginal
distributions of the four potential outcomes \(Y(x,m)\),
\(x,m\in\{0,1\}\). In the numerator of PC in
\eqref{eq:partial_pc_decomposition}, the four probabilities
\(S_{ab}\), \(a,b\in\{0,1\}\), enter jointly. There exist joint
distributions of these potential outcomes, preserving the specified
marginals, such that the \(S_{ab}\) simultaneously attain their lower
Fr\'echet endpoints \(L_{S_{ab}}\), and likewise their upper endpoints
\(U_{S_{ab}}\).

Consequently, for any fixed admissible mediator distribution
\((m_{ab})\), the numerator of PC can attain
\[
    \sum_{a,b}m_{ab}L_{S_{ab}}
    \qquad\text{and}\qquad
    \sum_{a,b}m_{ab}U_{S_{ab}}.
\]

\begin{proof}
Let \(Z\sim\operatorname{Unif}(0,1)\). For \(a\in\{0,1\}\), define
\(A_a:=\{Z\leq P_{0a}(\Omega_0)\}\), so that
\(\Pr(A_a)=P_{0a}(\Omega_0)\).

For the upper endpoints, define
\(B_b^U:=\{Z\leq P_{1b}(\Omega_1)\}\). Since both events are defined
by upper thresholds on the same variable \(Z\), they are nested. Hence
\[
A_a\cap B_b^U
=
\{Z\leq\min(P_{0a}(\Omega_0),P_{1b}(\Omega_1))\},
\]
and therefore
\[
\Pr(A_a\cap B_b^U)
=
\min\{P_{0a}(\Omega_0),P_{1b}(\Omega_1)\}
=
U_{S_{ab}}.
\]

For the lower endpoints, retain \(A_a\) and define instead
\(B_b^L:=\{Z>1-P_{1b}(\Omega_1)\}\). Here \(A_a\) contains the
smallest values of \(Z\), whereas \(B_b^L\) contains the largest.
Their overlap is therefore minimal and may be empty. Thus
\[
A_a\cap B_b^L
=
\{1-P_{1b}(\Omega_1)<Z\leq P_{0a}(\Omega_0)\},
\]
and hence
\[
\Pr(A_a\cap B_b^L)
=
[P_{0a}(\Omega_0)+P_{1b}(\Omega_1)-1]_+
=
L_{S_{ab}}.
\]

Because, within each construction, the same \(Z\) is used for both
values of \(a\) and \(b\), the four upper endpoints are attained
simultaneoulsy, and likewise the four lower endpoints.

In either construction, the events \(A_a\) and the corresponding
\(B_b\) determine whether \(Y(0,a)\) and
\(Y(1,b)\) belong to \(\Omega_0\) and \(\Omega_1\), respectively.
The specific outcome values can then be chosen so as to reproduce
their prescribed marginal distributions, without changing the
membership events and hence without changing \(S_{ab}\).

For fixed \((m_{ab})\), the simultaneous attainment of these endpoints yields the two corresponding values of the PC numerator stated in the lemma.
\qed
\end{proof}

The lemma resolves the outcome-response part of the problem. It remains
to minimize the attainable lower numerator and maximize the attainable
upper numerator over the admissible mediator tables.

As in Section~\ref{subsec:cm_bounds}, use \(t=m_{01}\) as the
single free parameter:
\[
\begin{aligned}
    m_{00}&=m_{0+}-t,
    &m_{01}&=t,\\
    m_{10}&=m_{+0}-m_{0+}+t,
    &m_{11}&=m_{+1}-t,
\end{aligned}
\]
where \(m_{01}^{\min}\leq t\leq m_{01}^{\max}\), with endpoints
given in \eqref{eq:cm_mediator_component_bounds}.
Increasing \(t\) increases \(m_{01}\) and \(m_{10}\), but decreases
\(m_{00}\) and \(m_{11}\). The four mediator probabilities therefore
cannot all be minimized or maximized together.

Substitution into either weighted sum gives an affine function of
\(t\), whose extrema occur at the endpoints of its admissible
interval. We therefore define
\begin{equation}
\begin{aligned}
    N^L_{PM}
    &:=
    \min_{t\in\{m_{01}^{\min},\,m_{01}^{\max}\}}
    \sum_{a,b\in\{0,1\}}m_{ab}(t)L_{S_{ab}},\\
    N^U_{PM}
    &:=
    \max_{t\in\{m_{01}^{\min},\,m_{01}^{\max}\}}
    \sum_{a,b\in\{0,1\}}m_{ab}(t)U_{S_{ab}},
\end{aligned}
\label{eq:partial_numerators}
\end{equation}
where all four \(m_{ab}\) are evaluated at the same value of \(t\)
using the expressions above. The endpoint giving the minimum need
not be the one giving the maximum.

Dividing these numerators by the identified positive denominator gives the bounds stated below.

\medskip
\noindent\textbf{Theorem (Sharp PC bounds with partial mediation).}

Fix an observed distribution of \((X,M,Y)\) compatible with the
partial mediation model and its positivity conditions, and a
counterfactual contrast \((\Omega_0,\Omega_1)\) with
\(\Pr(Y\in\Omega_1\mid X=1)>0\). Define
\begin{equation}
    L_{PM}
    :=
    \frac{N^L_{PM}}{\Pr(Y\in\Omega_1\mid X=1)},
    \qquad
    U_{PM}
    :=
    \frac{N^U_{PM}}{\Pr(Y\in\Omega_1\mid X=1)}.
    \label{eq:partial_bounds}
\end{equation}

Let \(\mathcal I_{PM}(\Omega_0,\Omega_1)\) denote the set of PC values
compatible with these assumptions and the observed distribution. Then
\begin{equation}
    \mathcal I_{PM}(\Omega_0,\Omega_1)
    =
    [L_{PM},U_{PM}].
    \label{eq:partial_identification_interval}
\end{equation}

\begin{proof}
The component bounds and the optimization over the admissible mediator
tables give
\[
    L_{PM}\leq\pc(\Omega_0,\Omega_1)\leq U_{PM}.
\]

To attain \(L_{PM}\), choose a mediator table giving the minimum in
\eqref{eq:partial_numerators}. By the lemma, there exists a joint
distribution of the outcome responses, preserving their prescribed
marginals, for which all four \(S_{ab}\) attain their lower endpoints
simultaneously. By the assumed independence
\(\mathbf M\cip\{Y(x,m)\}_{x,m}\), this outcome response distribution
can be combined independently with the chosen mediator values,
giving \(N^L_{PM}\), and hence \(L_{PM}\).

The same argument, using a mediator table giving the maximum in
\eqref{eq:partial_numerators} and a joint outcome distribution
attaining all upper endpoints, gives \(N^U_{PM}\), and consequently
\(U_{PM}\). 

Every intermediate value is also attainable. The mediator and outcome response distributions can be mixed separately and then joined independently, while preserving their marginals.
As the mixture varies, PC ranges continuously from \(L_{PM}\) to \(U_{PM}\),
and therefore attains every value between them.

Finally, for every compatible choice of \((m_{ab})\),
\[
\begin{aligned}
    \sum_{a,b\in\{0,1\}}m_{ab}U_{S_{ab}}
    &\leq
    \sum_{a,b\in\{0,1\}}m_{ab}P_{1b}(\Omega_1)\\
    &=
    \sum_{b\in\{0,1\}}m_{+b}P_{1b}(\Omega_1)\\
    &=
    \Pr(Y\in\Omega_1\mid X=1).
\end{aligned}
\]
Hence \(U_{PM}\leq1\), and no outer truncation at \(1\) is required.
\qed
\end{proof}

\subsection{Consequences and comparison}
\label{subsec:partial_comparison}

We now compare the partial mediation bounds with the basic bounds,
examine the possibility of strict improvement even when the contrast
is exhaustive, and recover complete
mediation by imposing the exclusion restriction.

\paragraph{Comparison with the basic bounds.}
Fix the observed distribution and the counterfactual contrast
\((\Omega_0,\Omega_1)\). Consider first the lower bound. For any
admissible mediator table, the smallest attainable partial
mediation PC numerator is
\[
\begin{aligned}
    \sum_{a,b}m_{ab}L_{S_{ab}}
    &=
    \sum_{a,b}m_{ab}
    [P_{0a}(\Omega_0)+P_{1b}(\Omega_1)-1]_+\\
    &\geq
    \left[
        \sum_{a,b}m_{ab}
        \{P_{0a}(\Omega_0)+P_{1b}(\Omega_1)-1\}
    \right]_+ \\
    &= [\Pr(Y(0)\in\Omega_0)+\Pr(Y(1)\in\Omega_1)-1]_+.
\end{aligned}
\]
The inequality uses the fact that the positive part of a weighted
average is no greater than the corresponding weighted average of the
positive parts. Using the marginal decompositions in
Section~\ref{subsec:partial_pc}, the expression on the right becomes precisely the numerator of the basic lower bound.

Similarly, for the upper bound, consider the corresponding weighted sum:
\[
\begin{aligned}
    \sum_{a,b}m_{ab}U_{S_{ab}}
    &=
    \sum_{a,b}m_{ab}
    \min\{P_{0a}(\Omega_0),P_{1b}(\Omega_1)\}\\
    &\leq
    \min\left\{
        \sum_{a,b}m_{ab}P_{0a}(\Omega_0),
        \sum_{a,b}m_{ab}P_{1b}(\Omega_1)
    \right\}\\
    &=
    \min\{\Pr(Y(0)\in\Omega_0),\Pr(Y(1)\in\Omega_1)\}.
\end{aligned}
\]
This final expression is the numerator of the basic upper bound.

Both comparisons remain valid after the minimization and maximization
in \eqref{eq:partial_numerators}, and division by the common positive PC denominator gives
\begin{equation}
    L_{\mathrm{basic}}\leq L_{PM},
    \qquad
    U_{PM}\leq U_{\mathrm{basic}},
    \qquad
    [L_{PM},U_{PM}]
    \subseteq
    [L_{\mathrm{basic}},U_{\mathrm{basic}}].
    \label{eq:partial_basic_comparison}
\end{equation}

The preceding inequalities also indicate when the improvement can be
strict. For the lower bound, this occurs when
\(P_{0a}(\Omega_0)+P_{1b}(\Omega_1)-1\) is positive in some
mediator configurations with positive weight, and negative in others.
In the basic bound these terms are averaged before taking the positive
part, so negative values can reduce the effect of the positive ones.
Under partial mediation, the positive part is taken within each
configuration before averaging, and this cancellation is avoided.

For the upper bound, the comparison is strict when the smaller
marginal changes between contributing configurations, that is,
\(P_{0a}(\Omega_0)<P_{1b}(\Omega_1)\) in some cells with
\(m_{ab}>0\), while the reverse inequality holds in others.
Taking the minimum within each cell then gives a smaller result
than taking the minimum after averaging.

These conditions concern a fixed choice of the mediator probabilities.
After the optimization in \eqref{eq:partial_numerators}, strict
improvement of the lower or upper bound requires the corresponding
comparison to be strict at both endpoint choices of \(t\).

Residual outcome mass may affect the response probabilities entering
these comparisons, but it is not necessary for a strict improvement.
Unlike complete mediation, partial mediation allows the lower bound
to improve even when \(\Omega_R=\varnothing\), as the following
binary case shows.

\paragraph{Binary outcomes.}
For \(\mathcal Y=\{0,1\}\), let \(\Omega_0=\{0\}\) and
\(\Omega_1=\{1\}\), so that \(\Omega_R=\varnothing\). In this case,
the response probabilities reduce to
\[
    P_{0a}(\Omega_0)=\Pr(Y(0,a)=0),
    \qquad
    P_{1b}(\Omega_1)=\Pr(Y(1,b)=1).
\]

Recall that, under complete mediation, an exhaustive contrast always gives
\(L_{CM}=L_{\mathrm{basic}}\).
In the partial mediation model, however,
both the lower and upper endpoints can improve with respect to the
corresponding basic bounds.

As an example, consider the following sufficient conditions,
for each \(b\in\{0,1\}\):
\[
    \Pr(Y(0,1)=0)+\Pr(Y(1,b)=1)
    <1<
    \Pr(Y(0,0)=0)+\Pr(Y(1,b)=1),
\]
together with
\[
    \Pr(Y(0,1)=0)
    <
    \Pr(Y(1,b)=1)
    <
    \Pr(Y(0,0)=0).
\]
The first condition makes the lower Fr\'echet term change sign
between the two mediator levels, while the second induces a change in the smaller marginal. Thus both comparisons are strict for any compatible mediator
distribution, and in particular at the endpoint distributions used
in the optimization. Consequently,
\[
    L_{\mathrm{basic}}<L_{PM}
    \leq U_{PM}<U_{\mathrm{basic}}.
\]

For example, suppose that \(m_{1+}=m_{+1}=0.5\), so that
\(m_{0+}=m_{+0}=0.5\), and let
\[
    P_{00}(\Omega_0)=0.8,\qquad
    P_{01}(\Omega_0)=0.2,\qquad
    P_{10}(\Omega_1)=P_{11}(\Omega_1)=0.5.
\]
These values satisfy the sufficient conditions above for both
values of \(b\), since
\(0.2+0.5<1<0.8+0.5\) and \(0.2<0.5<0.8\).
We now calculate the basic and partial mediation bounds for
these same probabilities.

Using the marginal decompositions in
Section~\ref{subsec:partial_pc}, the probabilities entering
the basic bounds are
\[
\begin{aligned}
    \Pr(Y\in\Omega_0\mid X=0)
    &=m_{0+}P_{00}(\Omega_0)+m_{1+}P_{01}(\Omega_0)\\
    &=0.5\times0.8+0.5\times0.2=0.5,\\
    \Pr(Y\in\Omega_1\mid X=1)
    &=m_{+0}P_{10}(\Omega_1)+m_{+1}P_{11}(\Omega_1)\\
    &=0.5\times0.5+0.5\times0.5=0.5.
\end{aligned}
\]
Thus the common denominator of PC is \(0.5\), and
\eqref{eq:basic_bounds} gives
\[
    L_{\mathrm{basic}}
    =\frac{[0.5+0.5-1]_+}{0.5}=0,
    \qquad
    U_{\mathrm{basic}}
    =\min\left\{1,\frac{0.5}{0.5}\right\}=1.
\]
The basic interval is therefore \([0,1]\).

For partial mediation, applying \eqref{eq:partial_frechet}
to the specified response probabilities gives, for each
\(b\in\{0,1\}\),
\[
\begin{aligned}
    L_{S_{0b}}&=[0.8+0.5-1]_+=0.3,\\
    L_{S_{1b}}&=[0.2+0.5-1]_+=0,\\
    U_{S_{0b}}&=\min\{0.8,0.5\}=0.5,\\
    U_{S_{1b}}&=\min\{0.2,0.5\}=0.2.
\end{aligned}
\]
By the compatibility lemma in
Section~\ref{subsec:partial_bounds}, the four lower endpoints
can be attained together, and likewise the four upper endpoints.

The joint mediator distribution remains undetermined. With the
specified margins, its cells are
\(m_{00}=m_{11}=0.5-t\) and \(m_{01}=m_{10}=t\), where
\(0\leq t\leq0.5\).
However, the outcome response bounds above are constant within
each row of the mediator table. Their weighted sums therefore
depend only on the fixed row margins:
\[
\begin{aligned}
    \sum_{a,b}m_{ab}L_{S_{ab}}
    &=0.3(m_{00}+m_{01})+0(m_{10}+m_{11})\\
    &=0.3m_{0+}=0.3\times0.5=0.15,\\
    \sum_{a,b}m_{ab}U_{S_{ab}}
    &=0.5(m_{00}+m_{01})+0.2(m_{10}+m_{11})\\
    &=0.5m_{0+}+0.2m_{1+}\\
    &=0.5\times0.5+0.2\times0.5=0.35.
\end{aligned}
\]
Neither expression depends on \(t\). Hence the minimization
and maximization in \eqref{eq:partial_numerators} give
\(N^L_{PM}=0.15\) and \(N^U_{PM}=0.35\).
Dividing by the common denominator, as in
\eqref{eq:partial_bounds}, yields
\[
    L_{PM}=\frac{0.15}{0.5}=0.3,
    \qquad
    U_{PM}=\frac{0.35}{0.5}=0.7.
\]
The sharp partial mediation interval is therefore \([0.3,0.7]\),
strictly narrower at both endpoints than the basic interval
\([0,1]\), despite the absence of residual outcome levels.

Partial mediation can therefore sharpen both bounds even for a
binary outcome, showing that residual outcome mass is not required
for strict improvement.

\paragraph{Recovery of complete mediation.}

To recover complete mediation, impose the individual-level
restriction
\[
    Y(0,m)=Y(1,m)=Y^\ast(m),
    \qquad m\in\{0,1\},
\]
before optimizing the joint response distributions.
Since \(\Omega_0\cap\Omega_1=\varnothing\), this gives
\[
    S_{mm}
    =
    \Pr\bigl(Y^\ast(m)\in\Omega_0,\,
             Y^\ast(m)\in\Omega_1\bigr)
    =0,
    \qquad m\in\{0,1\}.
\]
The numerator of PC then reduces to
\(m_{01}S_{01}+m_{10}S_{10}\), as in
\eqref{eq:cm_pc_decomposition}, and the relevant marginals become
\(P_{0a}(\Omega_0)=p_0^\ast(a)\) and
\(P_{1b}(\Omega_1)=p_1^\ast(b)\).

The compatibility lemma in Section~\ref{subsec:cm_bounds} shows
that the two remaining lower endpoints can be attained together,
and likewise the two upper endpoints. Since \(m_{01}\) and
\(m_{10}\) increase together with \(t\), their nonnegative weighted
sums are minimized at \(m_{01}^{\min}\) and maximized at
\(m_{01}^{\max}\). The resulting lower and upper numerators are
\[
    m_{01}^{\min}L_{S_{01}}+m_{10}^{\min}L_{S_{10}},
    \qquad
    m_{01}^{\max}U_{S_{01}}+m_{10}^{\max}U_{S_{10}},
\]
recovering the complete mediation bounds in
\eqref{eq:cm_sharp_bounds}.

The structural restriction is essential here, as it requires
\(Y(0,m)\) and \(Y(1,m)\) to coincide for each individual,
not merely to have the same marginal distribution.

\section{Discussion}
\label{sec:discussion}

The results of this paper show that bounds on the Probability of
Causation depend both on the causal information available and on the
counterfactual contrast that defines the attribution question.
The contribution of additional causal information depends on the role
it plays within the causal structure and on the assumptions used to
identify PC. This point emerges already in the covariate analysis. Under
randomization, a pre-treatment covariate is not needed to identify the
potential outcome marginals, but may still lead to narrower bounds. In
an observational setting, the same covariate may instead be required
for treatment exchangeability. The counterfactual distribution relevant
to a treated individual must then be standardized to the covariate
distribution among the treated before the additional information within
covariate strata is used. Identification and refinement are therefore
distinct roles of covariate information.

Under complete mediation, the distinction between exhaustive and
non-exhaustive contrasts becomes central. For an exhaustive contrast,
the complete mediation lower bound coincides with the basic lower
bound. This includes the binary outcome case and the ordinal threshold
contrasts considered by Sun, Shi and Zhao \cite{SunShiZhao2025}.
When outcome values are left outside the contrast, residual outcome
mass can instead produce a strict improvement in the lower bound.
The improvement is not automatic, but depends on how this mass is
distributed together with the mediator and outcome response
probabilities. The upper bound may also improve relative to the basic
one.

Partial mediation provides a different source of information. When the
mediator is unchanged, the outcome need not be, and the configurations
with \(M(0)=M(1)\) may also contribute to PC. As a consequence, both
endpoints can improve strictly relative to the basic bounds even for a
binary outcome, where no residual outcome levels are present. Thus the
role of residual outcome mass differs fundamentally between complete
and partial mediation.

The formulation provides a common framework for attribution
questions involving discrete and continuous outcomes. The bounds
and their attainability depend on the probabilities assigned to
the chosen outcome sets, while the full marginal distributions
are preserved within those sets.

Wang et al.\ \cite{Wang2026Multivalued} also study PC under partial
mediation, allowing treatment, mediator and outcome to be multivalued.
Their formulation focuses on contrasts between specified outcome
levels under different treatment levels. The present analysis moves in
a different direction: treatment and mediator remain binary, while the
counterfactual question is defined through arbitrary disjoint outcome
sets \(\Omega_0\) and \(\Omega_1\). The two approaches therefore
extend the partial mediation problem along different dimensions.

An important part of the analysis is the sharpness of the resulting
bounds. The probabilities entering PC cannot be varied independently:
the outcome response probabilities must belong to a common joint
distribution, and the mediator probabilities must form a single table
with the identified margins. The compatibility arguments developed for
complete and partial mediation ensure that the stated endpoints are
jointly attainable and therefore define sharp identification regions,
rather than only valid outer bounds.

The intepretation of these results remains conditional on the causal
assumptions used to derive them. In particular, the mediation analyses
rely on treatment exchangeability and independence between the mediator
and outcome response mechanisms, while complete mediation additionally
requires the outcome response to be unchanged by treatment when the
mediator is held fixed. 

The present work focuses on binary treatment and mediator variables in
order to make the joint compatibility structure explicit. Natural
extensions include multivalued mediators and treatments, statistical
inference for estimated bounds, and sensitivity analysis for the
response-mechanism independence assumptions. More generally, the
results emphasize that what can be learned about the cause of an
individual outcome depends not only on the available causal structure,
but also on the precise counterfactual question being asked.

\vspace{-0.5cm}

\section*{Acknowledgements}
This work was supported in part by a grant of access to OpenAI models through
the ChatGPT for Academic Researchers program.\\
ChatGPT (OpenAI, model 5.6-Sol) and Claude (Anthropic,
model Opus 5.5) were used to obtain critical feedback on
manuscript drafts, discuss mathematical arguments, and assist with drafting
and revising the text. The authors reviewed and revised all
retained AI-assisted material, and independently verified the mathematical
arguments, calculations and references. They confirm the originality and
accuracy of the final manuscript and take full responsibility for its content.

\end{document}